\documentclass[11pt,reqno]{amsart}
\usepackage[a4paper,margin=28mm]{geometry}
\usepackage[T1]{fontenc}
\usepackage{lmodern}
\usepackage{amsmath,amssymb,amsthm,mathtools}
\usepackage{microtype,booktabs,array,enumitem}
\usepackage{tikz}
\usetikzlibrary{arrows.meta,calc}
\usepackage[colorlinks,linkcolor=blue!50!black,citecolor=blue!50!black,urlcolor=blue!50!black]{hyperref}
\usepackage{aliascnt}
\usepackage[capitalise,noabbrev]{cleveref}

\numberwithin{equation}{section}
\newtheorem{theorem}{Theorem}[section]
\newcommand{\sharedthm}[3]{\newaliascnt{#1}{theorem}\newtheorem{#1}[#1]{#2}\aliascntresetthe{#1}\crefname{#1}{#2}{#3}}
\sharedthm{proposition}{Proposition}{Propositions}
\sharedthm{lemma}{Lemma}{Lemmas}
\sharedthm{corollary}{Corollary}{Corollaries}
\theoremstyle{definition}
\sharedthm{definition}{Definition}{Definitions}
\sharedthm{example}{Example}{Examples}
\sharedthm{convention}{Convention}{Conventions}
\theoremstyle{remark}
\sharedthm{remark}{Remark}{Remarks}

\newcommand{\ip}[2]{\langle #1,#2\rangle}
\newcommand{\norm}[1]{\lVert #1\rVert}
\newcommand{\bone}{\mathbf{1}}
\newcommand{\EE}{\mathbb{E}}
\newcommand{\RR}{\mathbb{R}}
\newcommand{\modeN}{\ensuremath{\mathsf{N}}}
\newcommand{\modeM}{\ensuremath{\mathsf{M}}}
\newcommand{\tr}{^{\mathsf T}}
\newcommand{\cE}{\mathcal{E}}
\newcommand{\cB}{\mathcal{B}}
\newcommand{\leanurl}{https://github.com/greg-const/boesch-maximizers-almost-regular}

\setlist[enumerate]{label=\textup{(\roman*)},leftmargin=2.2em}
\allowdisplaybreaks[1]
\tikzset{
  vx/.style={circle,draw,fill=white,inner sep=0pt,minimum size=15pt,font=\small},
  sm/.style={circle,draw,fill=white,inner sep=0pt,minimum size=5pt},
  blk/.style={draw,rounded corners=2pt,minimum width=2.9cm,minimum height=.7cm},
  del/.style={line width=1pt,dash pattern=on 3pt off 2pt},
  ins/.style={line width=1.4pt},
  lab/.style={font=\footnotesize}
}

\makeatletter
\let\amsartsetauthors\@setauthors
\def\@setauthors{\amsartsetauthors
  \begingroup\centering\normalfont\footnotesize
  \vskip4pt Georgia Institute of Technology\par
  \href{mailto:gconstantine7@gatech.edu}{gconstantine7@gatech.edu}\par
  \endgroup}
\makeatother

\begin{document}

\title[Graphs with the maximum number of spanning trees]{Graphs with the maximum number of spanning trees are almost regular}

\author{Gregory P. Constantine}
\thanks{The Lean proof of \cref{thm:main} is available at \url{\leanurl}.}
\date{December 2026}


\begin{abstract}
We prove that every simple graph that maximizes the number of spanning trees among graphs with $n\ge3$ vertices and $m\ge n$ edges is almost regular, that is, its maximum and minimum degrees differ by at most one. This is the degree conjecture attributed to Boesch. The theorem has also been formally proved in \href{\leanurl}{Lean}. The proof compares a maximizer with the graphs obtained from it by replacing one edge, by switching two edges, and, when the minimum degree is two, by contracting an edge and splitting a vertex. Each comparison is expressed through the ratios $F_{xy}/\tau(G)$, where $F_{xy}$ counts spanning forests with two components separating $x$ and $y$; on the Laplacian side these are effective resistances. Single replacements exclude a degree gap of three or more, and the complete bipartite graphs $K_{b,b+2}$ show that they cannot exclude a gap of two. For a gap of two we sum the inequalities coming from degree-preserving switches over a matching of the private neighbours of two vertices, and obtain an upper bound on the ratio of an arbitrary pair that improves with each common neighbour. Combining this with a variational lower bound yields a single inequality in the edge counts between the neighbourhoods of a vertex of maximum degree and a vertex of minimum degree. It is contradicted by a polynomial sign computation when the minimum degree is at least ten and by finite computations in exact rational arithmetic for minimum degrees three to nine.
\end{abstract}

\maketitle

\section{Introduction}\label{sec:intro}

\subsection{The problem and the result}
All graphs in this paper are finite, simple and undirected. For a graph $G$ we write $\tau(G)$ for its number of spanning trees, counted by edge sets, and $\Delta(G)$, $\delta(G)$ for its maximum and minimum degrees. Fix the number $n$ of vertices and the number $m$ of edges. A graph is called \emph{$t$-optimal} if it maximizes $\tau$ among all graphs with $n$ vertices and $m$ edges, and \emph{almost regular} if $\Delta(G)-\delta(G)\le 1$. Which graphs are $t$-optimal is known only for restricted ranges of $(n,m)$; see~\cite{Romero} for a survey. The degree conjecture predicts the entire degree sequence of a $t$-optimal graph even where the optimal graphs themselves are unknown.

\begin{theorem}\label{thm:main}
Let $n\ge 3$ and $n\le m\le\binom n2$. If $G$ maximizes the number of spanning trees among simple graphs with $n$ vertices and $m$ edges, then
\[
  \Delta(G)-\delta(G)\le 1 .
\]
\end{theorem}

\begin{corollary}\label{cor:degrees}
In the situation of \cref{thm:main} write $2m=nq+r$ with $0\le r<n$. Then exactly $r$ vertices of $G$ have degree $q+1$ and the other $n-r$ vertices have degree $q$. In particular $G$ is regular whenever $n$ divides $2m$.
\end{corollary}

\begin{proof}
Put $b=\delta(G)$. By \cref{thm:main} every degree is $b$ or $b+1$. If $j$ vertices have degree $b+1$, then $0\le j<n$ because some vertex has degree $b$, and $2m=nb+j$. Uniqueness of division with remainder gives $b=q$ and $j=r$.
\end{proof}

The theorem concerns \emph{every} maximizer, and the hypothesis $m\ge n$ cannot be dropped. For $m=n-1$ every connected graph is a tree, all trees tie with $\tau=1$, and the star $K_{1,n-1}$ has $\Delta-\delta=n-2$. For $m<n-1$ every graph has $\tau=0$. For $m\ge n$ a cycle with additional edges is connected, so a maximizer has $\tau>0$; it is connected and contains a cycle.

\subsection{Formal proof}\label{sec:lean}
\Cref{thm:main} has been formally proved in Lean~4~\cite{Lean4} with the mathlib library~\cite{mathlib}. The proof is available at
\begin{center}
\url{\leanurl}.
\end{center}
The formal statement is \cref{thm:main} for graphs on the vertex set $\{0,\dots,n-1\}$, and the proof uses no axioms beyond the three standard ones of Lean.

\subsection{Earlier work on spanning trees}
By Kirchhoff's theorem~\cite{Kirchhoff} the number of spanning trees is determined by the Laplacian spectrum, and much of what is known about its maximum comes from spectral arguments. Kelmans and Chelnokov~\cite{KelmansChelnokov} showed that a complete graph with a matching removed is $t$-optimal, and Cheng~\cite{Cheng} proved the same for regular complete multipartite graphs, motivated by the optimal design of experiments. Petingi and Rodr\'{\i}guez~\cite{PetingiRodriguez02} extended Cheng's theorem to almost regular complete multipartite graphs, and further families with sparse complements are treated in~\cite{PetingiBoeschSuffel,PetingiRodriguez02}.

For regular graphs, Constantine, Ganesh and Magda~\cite{ConstantineGaneshMagda} express the number of spanning trees through closed walks in the complementary graph and derive bounds from this formula. Constantine and Magda~\cite{ConstantineMagda} show that certain graphs with few distinct Laplacian eigenvalues, among them the known triangle-free strongly regular graphs, have the maximum number of spanning trees among almost regular graphs of the same order and size. They also point out that it was not known whether the search for $t$-optimal graphs can be restricted to almost regular graphs. \Cref{thm:main} shows that it can for $m\ge n$, so in this range a graph that is optimal among almost regular graphs is $t$-optimal.

The conjecture that $t$-optimal graphs are almost regular is usually attributed to Boesch~\cite{Boesch}. It is stated explicitly by Petingi and Rodr\'{\i}guez~\cite{PetingiRodriguez99} and discussed in Romero's survey~\cite{Romero}; see also~\cite{Gilbert,RomeroPetingi}. We make no claim about the boundary convention of the 1986 paper itself; our hypothesis $m\ge n$ states the boundary explicitly. Two other problems should not be confused with this one. Maximizing the all-terminal reliability polynomial simultaneously at every edge survival probability is a stronger requirement than $t$-optimality~\cite{Boesch,Romero}, and the \emph{minimum} number of spanning trees among connected graphs was determined in~\cite{Bogdanowicz}.

\subsection{Why balancing one edge at a time is not enough}
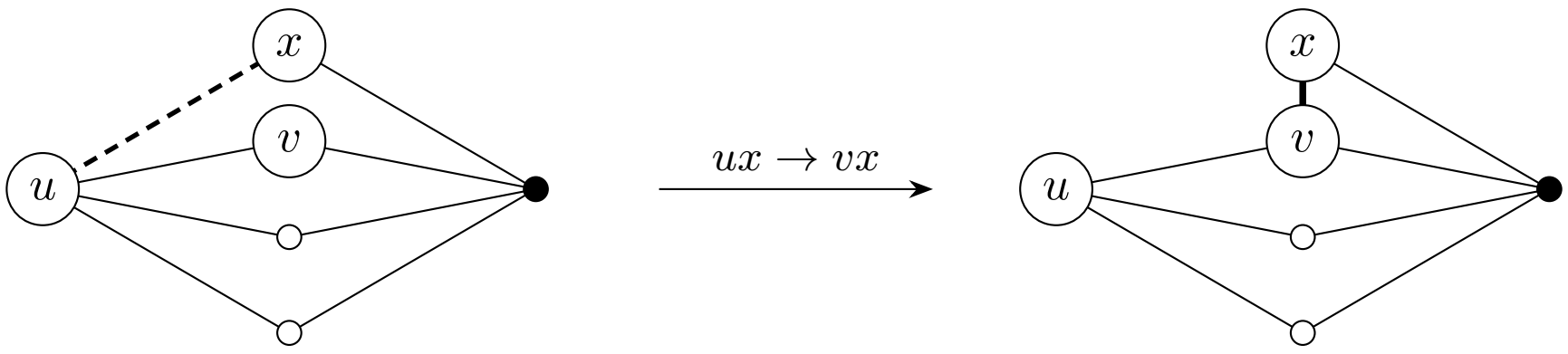
\begin{figure}[ht]
\centering
\begin{tikzpicture}[x=1cm,y=1cm]
\foreach \shift/\kind in {0/0,7.4/1}{
 \begin{scope}[xshift=\shift cm]
 \coordinate (u) at (0,0); \coordinate (o) at (3.6,0);
 \foreach \i in {0,1,2,3}{
   \coordinate (m\i) at (1.8,1.05-.7*\i);
   \draw (o)--(m\i);
   \ifnum\i>0 \draw (u)--(m\i);\fi
 }
 \ifnum\kind=0 \draw[del](u)--(m0);
 \else \draw[ins](m1)--(m0);\fi
 \node[vx] at (u) {$u$};
 \node[sm,fill=black] at (o) {};
 \node[vx] at (m0) {$x$}; \node[vx] at (m1) {$v$};
 \node[sm] at (m2) {}; \node[sm] at (m3) {};
 \end{scope}
}
\draw[-{Stealth[length=5pt]}] (4.5,0) -- node[lab,above] {$ux\to vx$} (6.5,0);
\end{tikzpicture}
\caption{In $K_{2,4}$ the replacement $ux\to vx$ equalises the degrees of $u$ and $v$ but leaves the number of spanning trees at $32$.}\label{fig:k24}
\end{figure}

The natural approach is to move an edge away from a vertex of large degree towards a vertex of small degree and to show that the tree count increases. This fails already for six vertices and eight edges. In $K_{2,4}$ let $u$ be a vertex of degree four and let $v$, $x$ be two distinct vertices of degree two, so that $ux$ is an edge and $vx$ is not; see \cref{fig:k24}. Replacing the edge $ux$ by $vx$ makes the two degrees equal, yet the tree count stays at $\tau(K_{2,4})=32$. On the other hand $K_{3,3}$ minus an edge has the same order and size and $36$ spanning trees. In fact no single-edge replacement increases the tree count of $K_{b,b+2}$ for any $b\ge 2$ (\cref{rem:single}), although this graph is never a maximizer (\cref{prop:triangle}). A proof of \cref{thm:main} must therefore use changes that involve several edges.

\subsection{Outline of the proof}
Let $G$ be a maximizer and write $a=\Delta(G)$, $b=\delta(G)$. A \emph{two-forest} is a spanning forest with exactly two components. For vertices $x\ne y$ let $F_{xy}$ be the number of two-forests in which $x$ and $y$ lie in different components, and put $R_{xy}=F_{xy}/\tau(G)$. Adding a missing edge $xy$ multiplies $\tau$ by $1+R_{xy}$ and deleting a present edge multiplies it by $1-R_{xy}$. By Kirchhoff's matrix-tree theorem $R_{xy}$ is the squared norm of $e_x-e_y$ in the inner product defined by the inverse of the reduced Laplacian, commonly called the effective resistance or resistance distance~\cite{KleinRandic}. All comparisons are carried out in this inner product, and no electrical background is needed. The argument has three parts.

\emph{Reduction to a gap of two (\cref{sec:prelim,sec:edge,sec:gap3,sec:gap2,sec:mindeg2}).} The optimality of $G$ against every replacement of an edge $e$ by a non-edge $f$ gives the inequality $(1-R_e)R_f-R_e+\ip{b_e}{b_f}^2\le 0$. From it we derive a sharp upper bound $R_{ui}\le K_d=(2d-3)/(d(d-2))$ for every edge at a vertex of degree $d\ge3$, with equality only on edges that lie in no triangle. Transferring one edge from a vertex of degree $a$ to a vertex of degree $b$ then contradicts this bound as soon as $a-b\ge 3$. When $a=b+2$ the leading terms of the two sides tie, and the equality analysis shows that an edge between a vertex of degree $a$ and a vertex of degree $b$ that lies in no triangle forces $G=K_{b,b+2}$, which is not a maximizer. The case $b=2$ is settled separately by contracting an edge, splitting a vertex and exploiting a tie.

\emph{The switch inequality (\cref{sec:switch,sec:choice}).} For two vertices $s,t$ and private neighbours $x$ of $s$ and $y$ of $t$, the switch $sx,ty\to tx,sy$ preserves all degrees. Its optimality inequality controls exactly the difference of two terms in an identity for $R_{st}$. Matching the private neighbours of $t$ to private neighbours of $s$ and summing yields an upper bound on $R_{st}$ for an \emph{arbitrary} pair, in which each common neighbour of $s$ and $t$ removes one term (\cref{prop:switch}). We then choose a vertex $u$ of degree $a$ and a vertex $v$ of degree $b$, adjacent if possible, with an extremal number $c$ of common neighbours.

\emph{One inequality in neighbourhood counts (\cref{sec:example,sec:master,sec:large,sec:small,sec:last}).} Write $A$, $B$, $C$ for the neighbours of $u$ only, of $v$ only, and of both. Summing the transfer inequalities over $A$ and testing the resulting squared norm against a labelling that is constant on $A$, $B$, $C$ and zero far away gives a single inequality $0\le\cE$ (\cref{prop:master}) in the edge counts between these sets, their mean degrees and a few pair ratios, whatever the order of the graph. The switch inequality bounds the pair ratios in terms of the same edge counts. For $b\ge 10$ the labels can be chosen so that $\cE$ is bounded by an expression that is affine in the counts with coefficients of known sign, and its value at the extreme points is negative; this is a finite list of sign conditions on polynomials in $1/b$ and $|B|/(b-e)$. For $3\le b\le 9$ the same inequality is evaluated over all integer values of the relevant counts. Two configurations with $b=3$ remain and are excluded by a separate argument with $930$ patterns. \Cref{sec:example} works out one small case by hand to show the mechanism.

\subsection{Conventions}
For a vertex $x$ we write $N(x)$ for its set of neighbours and $d_x=|N(x)|$. We write $\bone_{P}$ for the indicator of a statement $P$ and $\bone_I$ for the indicator vector of a vertex set $I$. A \emph{replacement} $e\to f$ deletes the edge $e$ and inserts the non-edge $f$; it does not change $n$ or $m$. Several letters ($D$, $H$, $P$, $S$, $T$, $h$, $r$, $s$, $t$, among others) are used with different meanings in different sections; each section states its own notation, and the meaning is fixed within a section.

\section{Preliminaries}\label{sec:prelim}

\subsection{Forest ratios}
Let $G=(V,E)$ be a connected graph with $n$ vertices.

\begin{definition}\label{def:ratio}
A \emph{two-forest} of $G$ is a spanning forest with exactly two components. For distinct vertices $x,y$ let $F_{xy}$ be the number of two-forests of $G$ in which $x$ and $y$ lie in different components, and put
\[
  R_{xy}=\frac{F_{xy}}{\tau(G)},\qquad R_{xx}=0 .
\]
\end{definition}

\begin{lemma}\label{lem:addelete}
For distinct vertices $x,y$ of a connected graph $G$,
\begin{equation}\label{eq:addelete}
 \frac{\tau(G+xy)}{\tau(G)}=1+R_{xy}\quad(xy\notin E),\qquad
 \frac{\tau(G-xy)}{\tau(G)}=1-R_{xy}\quad(xy\in E).
\end{equation}
Consequently, for an edge $xy$ the number $R_{xy}$ is the probability that a uniformly chosen spanning tree contains $xy$, and $\sum_{xy\in E}R_{xy}=n-1$.
\end{lemma}

\begin{proof}
If $xy\notin E$, removing $xy$ from a spanning tree of $G+xy$ that contains it gives a two-forest of $G$ separating $x$ and $y$, and this is a bijection; the spanning trees of $G+xy$ avoiding $xy$ are those of $G$. If $xy\in E$, the same map is a bijection from the spanning trees of $G$ containing $xy$ to the two-forests of $G$ separating $x,y$, since such a forest cannot contain $xy$. The last assertion follows because every spanning tree has $n-1$ edges.
\end{proof}

Thus on an edge $R_{xy}\le 1$, with equality exactly for bridges, while on a non-edge $R_{xy}$ is a relative gain and may exceed one.

\begin{lemma}\label{lem:side}
Let $u,v$ be distinct vertices, write $R=R_{uv}$, and for every vertex $i$ put
\begin{equation}\label{eq:gdef}
 g_i=\tfrac12\bigl(R_{ui}+R-R_{vi}\bigr).
\end{equation}
Then $\tau(G)\,g_i$ is the number of two-forests in which $u$ lies in one component and both $i$ and $v$ lie in the other. In particular $0\le g_i\le R$, $g_u=0$, $g_v=R$, and in a uniformly chosen two-forest separating $u$ and $v$ the vertex $i$ lies on the side of $v$ with probability $g_i/R$.
\end{lemma}

\begin{proof}
A two-forest contributes $\bone_{u|i}+\bone_{u|v}-\bone_{v|i}$ to $F_{ui}+F_{uv}-F_{vi}$, where $\bone_{x|y}$ indicates that $x,y$ are separated. Since there are only two components, this equals $2$ if $u$ is separated from both $i$ and $v$, and $0$ in every other case.
\end{proof}

\subsection{The Laplacian inner product}
Let $e_x$ denote the coordinate vector of the vertex $x$ in $\RR^V$, put $b_{xy}=e_x-e_y$, and let
\[
  L=\sum_{xy\in E}b_{xy}b_{xy}\tr
\]
be the Laplacian of $G$. Fix a vertex and use the subscript $0$ for the deletion of the corresponding coordinate from vectors and of the corresponding row and column from matrices. Kirchhoff's matrix-tree theorem~\cite{Kirchhoff,Williamson} states that $\tau(G)=\det L_0$. Since $G$ is connected, $L_0$ is positive definite. For vectors $Y,Z\in\RR^V$ with coordinate sum zero we define
\begin{equation}\label{eq:ip}
 \ip YZ=Y_0\tr L_0^{-1}Z_0,\qquad \norm Y^2=\ip YY .
\end{equation}

\begin{lemma}\label{lem:ipbasic}
Let $Y$ be a vector with coordinate sum zero and let $\phi\in\RR^V$ be arbitrary. Then
\begin{equation}\label{eq:ipL}
 \ip{Y}{L\phi}=Y\tr\phi .
\end{equation}
The form $\ip\cdot\cdot$ is a positive definite inner product on the space of vectors of coordinate sum zero, and it does not depend on the deleted vertex. Moreover, for all vertices $x,y,u,v,i$,
\begin{equation}\label{eq:Rnorm}
 \norm{b_{xy}}^2=R_{xy},\qquad \ip{b_{ui}}{b_{uv}}=g_i ,
\end{equation}
with $g_i$ as in \eqref{eq:gdef}.
\end{lemma}

\begin{proof}
Adding a constant to $\phi$ changes neither $L\phi$ nor $Y\tr\phi$, so we may assume that $\phi$ vanishes at the deleted vertex. Then $(L\phi)_0=L_0\phi_0$ and $\ip{Y}{L\phi}=Y_0\tr\phi_0=Y\tr\phi$. Every vector of coordinate sum zero is of the form $L\phi$, so \eqref{eq:ipL} determines the form, which is therefore independent of the deleted vertex; positive definiteness is inherited from $L_0$.

Let $x\ne y$. If $xy\notin E$, the Laplacian of $G+xy$ is $L+b_{xy}b_{xy}\tr$, and the matrix determinant lemma gives $\tau(G+xy)=\det L_0\,(1+\norm{b_{xy}}^2)$. If $xy\in E$ the same computation with $L-b_{xy}b_{xy}\tr$ gives $\tau(G-xy)=\det L_0\,(1-\norm{b_{xy}}^2)$. Comparing with \eqref{eq:addelete} proves the first identity in \eqref{eq:Rnorm}. The second follows by polarization, since $b_{ui}-b_{uv}=b_{vi}$:
\[
 \ip{b_{ui}}{b_{uv}}=\tfrac12\bigl(\norm{b_{ui}}^2+\norm{b_{uv}}^2-\norm{b_{vi}}^2\bigr)=g_i .\qedhere
\]
\end{proof}

The quantity $R_{xy}=\norm{b_{xy}}^2$ is usually called the \emph{effective resistance} between $x$ and $y$.

\begin{lemma}[Exchange formula]\label{lem:exchange}
Let $e$ be an edge and $f$ a non-edge of a connected graph $G$, each with an arbitrary orientation, and put $r_e=R_e$, $q_e=1-r_e$. Then
\begin{equation}\label{eq:exchange}
 \frac{\tau(G-e+f)}{\tau(G)}-1=q_eR_f-r_e+\ip{b_e}{b_f}^{2}.
\end{equation}
\end{lemma}

\begin{proof}
The Laplacian of $G-e+f$ is $L+UV$ with $U=(-b_e\ \ b_f)$ and $V=(b_e\ \ b_f)\tr$. By $\det(I+XY)=\det(I+YX)$ applied to the reduced matrices,
\[
 \frac{\tau(G-e+f)}{\tau(G)}
 =\det\begin{pmatrix}1-r_e&\ip{b_e}{b_f}\\ -\ip{b_e}{b_f}&1+R_f\end{pmatrix}
 =(1-r_e)(1+R_f)+\ip{b_e}{b_f}^2 ,
\]
and $(1-r_e)(1+R_f)-1=q_eR_f-r_e$.
\end{proof}

If $G$ is a maximizer, the left side of \eqref{eq:exchange} is at most zero for every edge $e$ and non-edge $f$. Dropping the square already bounds every $R_f$ in terms of a single $r_e$; keeping it distinguishes the different ways of moving one endpoint of an edge.

\begin{lemma}[Harmonicity]\label{lem:harmonic}
Let $u\ne v$ and let $g$ be as in \eqref{eq:gdef}. For every vertex $i$,
\begin{equation}\label{eq:harmonic}
 \sum_{j\in N(i)}(g_i-g_j)=\bone_{i=v}-\bone_{i=u},\qquad g_u=0,\quad g_v=R_{uv}.
\end{equation}
In particular $g_i$ is the average of $g$ over $N(i)$ for every $i\notin\{u,v\}$, and
\begin{equation}\label{eq:sumsg}
 \sum_{j\in N(u)}g_j=1,\qquad \sum_{j\in N(v)}g_j=d_vR_{uv}-1 .
\end{equation}
\end{lemma}

\begin{proof}
By \eqref{eq:Rnorm}, $g_i=\ip{b_{ui}}{b_{uv}}$. Since $\sum_{j\in N(i)}(b_{uj}-b_{ui})=\sum_{j\in N(i)}(e_i-e_j)=Le_i$, \eqref{eq:ipL} gives $\sum_{j\in N(i)}(g_j-g_i)=\ip{Le_i}{b_{uv}}=e_i\tr b_{uv}=\bone_{i=u}-\bone_{i=v}$. The two sums in \eqref{eq:sumsg} are the cases $i=u$ and $i=v$.
\end{proof}

For a labelling $\phi\in\RR^V$ put
\[
 Q(\phi)=\phi\tr L\phi=\sum_{ij\in E}(\phi_i-\phi_j)^2=\norm{L\phi}^2 ,
\]
where the last equality is \eqref{eq:ipL} with $Y=L\phi$.

\begin{lemma}[Variational formulas]\label{lem:variational}
For every vector $Y$ of coordinate sum zero and all distinct vertices $u,v$,
\begin{equation}\label{eq:variational}
 \norm{Y}^2=\max_{\phi\in\RR^V}\bigl\{2Y\tr\phi-Q(\phi)\bigr\},\qquad
 \frac1{R_{uv}}=\min_{\phi_u=0,\ \phi_v=1}Q(\phi).
\end{equation}
The minimum is attained exactly at $\phi=g/R_{uv}$, with $g$ as in \eqref{eq:gdef}.
\end{lemma}

\begin{proof}
By \eqref{eq:ipL}, $0\le\norm{Y-L\phi}^2=\norm Y^2-2Y\tr\phi+Q(\phi)$, with equality when $L\phi=Y$. For the second formula, the Cauchy--Schwarz inequality gives $(\phi_v-\phi_u)^2=\ip{b_{vu}}{L\phi}^2\le R_{uv}Q(\phi)$, so $Q(\phi)\ge1/R_{uv}$ when $\phi_u=0$, $\phi_v=1$. By \eqref{eq:harmonic}, $Lg=b_{vu}$, so $\phi=g/R_{uv}$ satisfies the constraints and $Q(\phi)=\norm{b_{vu}}^2/R_{uv}^2=1/R_{uv}$. The minimizer is unique because $Q$ is strictly convex on labellings with two prescribed values in a connected graph.
\end{proof}

Thus any labelling yields an \emph{upper} bound on $1/R_{uv}$, that is, a lower bound on $R_{uv}$, while optimality of $G$ yields upper bounds through \eqref{eq:exchange}.

\begin{corollary}\label{cor:lower}
Let $u,v$ be distinct vertices of degrees $i,j$ in a connected graph with at least three vertices, and put $f=\bone_{uv\in E}$. Then
\begin{equation}\label{eq:lower}
 R_{uv}\ge\frac{i+j-2f}{ij-f} .
\end{equation}
For $f=0$ the right side is $1/i+1/j$. For $f=1$ it is at least $2/(\Delta(G)+1)$.
\end{corollary}

\begin{proof}
Label $u$ by $0$, $v$ by $1$ and all other vertices by $s$. Then $Q=f+(i-f)s^2+(j-f)(1-s)^2$. The choice $s=(j-f)/(i+j-2f)$ gives $Q=(ij-f)/(i+j-2f)$, using $f^2=f$, and \eqref{eq:variational} gives \eqref{eq:lower}. For $f=1$ the function $(i+j-2)/(ij-1)$ is non-increasing in each of $i$ and $j$, since its partial derivative in $i$ is $-(j-1)^2/(ij-1)^2$; at $i=j=\Delta$ its value is $2/(\Delta+1)$.
\end{proof}

\begin{lemma}[Contraction]\label{lem:contraction}
Let $e$ be an edge of a connected graph $G$ and let $H=G/e$ be the multigraph obtained by contracting $e$. For a vector $Y$ on $V(G)$ of coordinate sum zero let $\bar Y$ be the vector on $V(H)$ obtained by adding the two merged coordinates. Then
\begin{equation}\label{eq:contraction}
 \tau(H)=R_e\,\tau(G),\qquad \norm{\bar Y}_H^2\le\norm Y_G^2 .
\end{equation}
\end{lemma}

\begin{proof}
Contraction is a bijection from the spanning trees of $G$ containing $e$ to the spanning trees of $H$, which gives the first statement by \cref{lem:addelete}. Labellings $\psi$ of $H$ correspond to labellings $\phi$ of $G$ that agree at the two ends of $e$, with $\bar Y\tr\psi=Y\tr\phi$ and $Q_H(\psi)=Q_G(\phi)$. Hence the maximum in \eqref{eq:variational} for $(H,\bar Y)$ is a maximum over a subset of the labellings admitted for $(G,Y)$.
\end{proof}

\subsection{Maximizers have no cut vertex}
\begin{convention}\label{conv:G}
From now on $n\ge3$, $n\le m\le\binom n2$, and $G$ is a graph with $n$ vertices and $m$ edges maximizing $\tau$. We write $a=\Delta(G)$ and $b=\delta(G)$. As noted in \cref{sec:intro}, $G$ is connected and contains a cycle. Whenever $e$ is an edge and $f$ a non-edge of $G$, \cref{lem:exchange} gives
\begin{equation}\label{eq:optimal}
 q_eR_f-r_e+\ip{b_e}{b_f}^2\le0 .
\end{equation}
\end{convention}

\begin{lemma}\label{lem:cut}
The graph $G$ has no cut vertex. In particular $b\ge2$, $G$ has no bridge, and $R_{xy}<1$ for every edge $xy$.
\end{lemma}

\begin{proof}
Suppose $w$ is a cut vertex. Every cycle of $G$ lies in the subgraph induced by $w$ and one component of $G-w$; let $G_1$ be such a subgraph that contains a cycle, and let $x$ be a vertex of another component of $G-w$. Among the vertices of $G_1$ that lie on a cycle choose $u$ at minimum distance from $w$ in $G_1$, and let $P$ be a shortest $w,u$ path in $G_1$. Every edge of $P$ is a bridge of $G_1$, since otherwise a vertex of $P$ closer to $w$ than $u$ would lie on a cycle. Let $uz$ be an edge of a cycle through $u$, and put $H=G-uz$, which is connected. If $u\ne w$ then $z\ne w$ by the choice of $u$.

We claim that every $z,x$ path in $H$ passes through $u$. Such a path passes through $w$, and its part from $z$ to $w$ lies in $G_1$. If $u=w$ there is nothing more to show. Otherwise the last edge of $P$ is a bridge of $G_1$ whose removal separates $w$ from $u$, and $z$ lies on the side of $u$ because it is joined to $u$ by the rest of the cycle. So the path must use this bridge and hence $u$.

Consequently every two-forest of $H$ separating $z$ from $u$ also separates $z$ from $x$. The converse fails: in a spanning tree of $H$ the $z,x$ path passes through $u$, and deleting one of its edges between $u$ and $x$ gives a two-forest that separates $z$ from $x$ but not from $u$. Therefore $F_{zx}(H)>F_{zu}(H)$, and by \cref{lem:addelete}
\[
 \tau(H+zx)=\tau(H)+F_{zx}(H)>\tau(H)+F_{zu}(H)=\tau(G).
\]
Since $z\ne w$ lies in a different component of $G-w$ than $x$, the pair $zx$ is a non-edge of $G$, and $H+zx$ is a simple graph with $n$ vertices and $m$ edges. This contradicts the maximality of $G$. The remaining assertions are immediate: a vertex of degree one or a bridge would produce a cut vertex because $n\ge3$, and $R_{xy}=1$ on an edge only for a bridge.
\end{proof}

\section{A sharp bound on edge inclusion}\label{sec:edge}

Suppose a vertex $u$ has degree $d$. A large value of $R_{ui}$ on an edge $ui$ indicates that the other $d-1$ edges at $u$ do little to connect $i$ to the rest of the graph, and we shall exploit this by moving one of those other edges to $i$.

\subsection{The row at a vertex}
Fix a vertex $u$ and index its neighbours by $i,j$. Put
\begin{equation}\label{eq:row}
 r_i=R_{ui},\qquad q_i=1-r_i,\qquad
 p_{ij}=\ip{b_{ui}}{b_{uj}}=\tfrac12\bigl(r_i+r_j-R_{ij}\bigr).
\end{equation}

\begin{lemma}\label{lem:row}
For $i,j\in N(u)$ we have $p_{ij}\ge0$, $p_{ii}=r_i$, and
\begin{equation}\label{eq:rowsum}
 \sum_{j\in N(u)}p_{ij}=1,\qquad\text{hence}\qquad \sum_{j\in N(u)\setminus\{i\}}p_{ij}=1-r_i .
\end{equation}
Moreover
\begin{equation}\label{eq:rowR}
 \sum_{j\in N(u)}R_{ij}=d_u\,r_i+\sum_{j\in N(u)}r_j-2 .
\end{equation}
If $i,j\in N(u)$ are distinct and non-adjacent, then the relative gain of the replacement $uj\to ij$ is $r_iq_j-2p_{ij}+p_{ij}^2$, and therefore
\begin{equation}\label{eq:rowmax}
 \max\{r_iq_j,\ r_jq_i\}\le 2p_{ij}-p_{ij}^2 .
\end{equation}
\end{lemma}

\begin{proof}
By \cref{lem:side} with $v=j$, $\tau(G)p_{ij}$ counts two-forests in which $i$ and $j$ both lie in the component not containing $u$; hence $p_{ij}\ge0$. Since $\sum_{j\in N(u)}b_{uj}=Le_u$, \eqref{eq:ipL} gives $\sum_jp_{ij}=\ip{b_{ui}}{Le_u}=b_{ui}\tr e_u=1$. Substituting $R_{ij}=r_i+r_j-2p_{ij}$ into \eqref{eq:rowsum} gives \eqref{eq:rowR}.

For the replacement $uj\to ij$ we have $b_{ij}=b_{uj}-b_{ui}$, so $\ip{b_{uj}}{b_{ij}}=r_j-p_{ij}$. By \eqref{eq:exchange} the relative gain is
\[
 (1-r_j)(r_i+r_j-2p_{ij})-r_j+(r_j-p_{ij})^2=r_i(1-r_j)-2p_{ij}+p_{ij}^2 ,
\]
which is at most zero by \eqref{eq:optimal}. Interchanging $i$ and $j$ gives \eqref{eq:rowmax}.
\end{proof}

\subsection{A minimum principle}
The smallest entry $p_{ij}$ of a row is the natural candidate for \eqref{eq:rowmax}. The difficulty is that $ij$ might already be an edge. The next lemma resolves this.

\begin{lemma}[Minimum principle]\label{lem:minprinciple}
Let $u\ne v$, let $g$ be as in \eqref{eq:gdef} and let $\mu=\min_{i\ne u,v}g_i$. If $\mu<R_{uv}/2$, then no vertex $i\notin\{u,v\}$ with $g_i=\mu$ is adjacent to $v$, and at least one such vertex is adjacent to $u$.
\end{lemma}

\begin{proof}
Let $S$ be the set of vertices $i\notin\{u,v\}$ with $g_i=\mu$, and recall that $g_u=0$, $g_v=R_{uv}$, and that $g_i$ is the average of $g$ over $N(i)$ for $i\in S$ (\cref{lem:harmonic}). Let $i\in S$. If $i$ is adjacent to both $u$ and $v$, then $d_i\mu\ge 0+R_{uv}+(d_i-2)\mu$, so $2\mu\ge R_{uv}$, a contradiction. If $i$ is adjacent to $v$ but not to $u$, then all neighbours of $i$ have value at least $\mu$ and $v$ has value $R_{uv}>\mu$, contradicting the averaging property. Hence no vertex of $S$ is adjacent to $v$. If $i\in S$ is not adjacent to $u$ either, then all its neighbours have value at least $\mu$, so by averaging they all belong to $S$. If no vertex of $S$ were adjacent to $u$, the set $S$ would thus be closed under taking neighbours, which is impossible in a connected graph because $u\notin S\ne\emptyset$.
\end{proof}

\subsection{The edge bound}
\begin{proposition}[Edge bound]\label{prop:edge}
Let $u$ be a vertex of degree $d\ge3$ and let $i\in N(u)$. Then
\begin{equation}\label{eq:edgebound}
 R_{ui}\le K_d:=\frac{2d-3}{d(d-2)} .
\end{equation}
If equality holds, then the edge $ui$ lies in no triangle and $R_{uj}=K_d$ for every $j\in N(u)$. In particular the inequality is strict whenever $ui$ lies in a triangle.
\end{proposition}

\begin{proof}
For $d=3$ we have $K_3=1$ and $R_{ui}<1$ by \cref{lem:cut}, so the bound holds strictly. Let $d\ge4$, write $R=r_i=R_{ui}$, and suppose that $R\ge K_d$. Apply \cref{lem:harmonic} to the pair $(u,i)$ in place of $(u,v)$; for $j\in N(u)$ the corresponding value is $g_j=p_{ij}$. By \eqref{eq:rowsum} the mean of $p_{ij}$ over the $d-1$ neighbours $j\ne i$ of $u$ is
\[
 t=\frac{1-R}{d-1}\le\frac{1-K_d}{d-1}=\frac{d-3}{d(d-2)}<\frac{K_d}2\le\frac R2 ,
\]
where we used $1-K_d=(d-1)(d-3)/(d(d-2))$. Hence the minimum $\mu$ of $g$ outside $\{u,i\}$ satisfies $\mu\le t<R/2$, and \cref{lem:minprinciple} supplies $j\in N(u)\setminus\{i\}$, not adjacent to $i$, with $p_{ij}=\mu\le t$. Since $R(1-R)\le\max\{R(1-r_j),r_j(1-R)\}$ whatever the order of $R$ and $r_j$, and $x\mapsto2x-x^2$ is increasing on $[0,1]$, \eqref{eq:rowmax} gives
\begin{equation}\label{eq:edgechain}
 R(1-R)\le\max\{R(1-r_j),\ r_j(1-R)\}\le2p_{ij}-p_{ij}^2\le2t-t^2 .
\end{equation}
A direct computation shows
\[
 2t-t^2-R(1-R)=\frac{(1-R)\,d(d-2)\,(K_d-R)}{(d-1)^2} .
\]
As $R<1$, this forces $R\le K_d$, which proves \eqref{eq:edgebound}.

Now suppose $R=K_d$. Then every inequality in \eqref{eq:edgechain} is an equality. In particular $\mu=t$, so every neighbour $j\ne i$ of $u$ attains the minimum $\mu$ of $g$; by \cref{lem:minprinciple} none of them is adjacent to $i$, that is, $ui$ lies in no triangle. For each such $j$ we may now apply \eqref{eq:rowmax} with $p_{ij}=t$: from $R(1-r_j)\le2t-t^2=R(1-R)$ we get $r_j\ge R$, and from $r_j(1-R)\le R(1-R)$ we get $r_j\le R$.
\end{proof}

Note that $K_d$ is decreasing in $d\ge3$, and that the complete bipartite graph $K_{s,d}$ attains \eqref{eq:edgebound} at its vertices of degree $d$ when $s=d-2$, by symmetry and \cref{lem:addelete}: every edge has inclusion probability $(s+d-1)/(sd)$.

\section{A degree gap of three is impossible}\label{sec:gap3}

\begin{figure}[ht]
\centering
\begin{tikzpicture}[x=1cm,y=1cm]
 \node[vx](u) at(3.4,0){$u$}; \node[vx](v) at(8.2,0){$v$};
 \draw[dashed] (u) -- node[above,lab] {if $e=1$} (v);
 \foreach \coord/\nm/\txt in {1.2/A/{neighbours of $u$ only},5.8/C/{common neighbours},10.4/B/{neighbours of $v$ only}}{
  \node[blk] (\nm) at (\coord,-1.3) {$\nm$};
  \node[lab] at(\coord,-1.95) {\txt};}
 \draw (u)--(A.north) (u)--($(C.north)+(-.5,0)$) (v)--($(C.north)+(.5,0)$) (v)--(B.north);
\end{tikzpicture}
\caption{The partition \eqref{eq:ABC} of the neighbours of $u$ and $v$. Neither $u$ nor $v$ belongs to a set.}\label{fig:abc}
\end{figure}
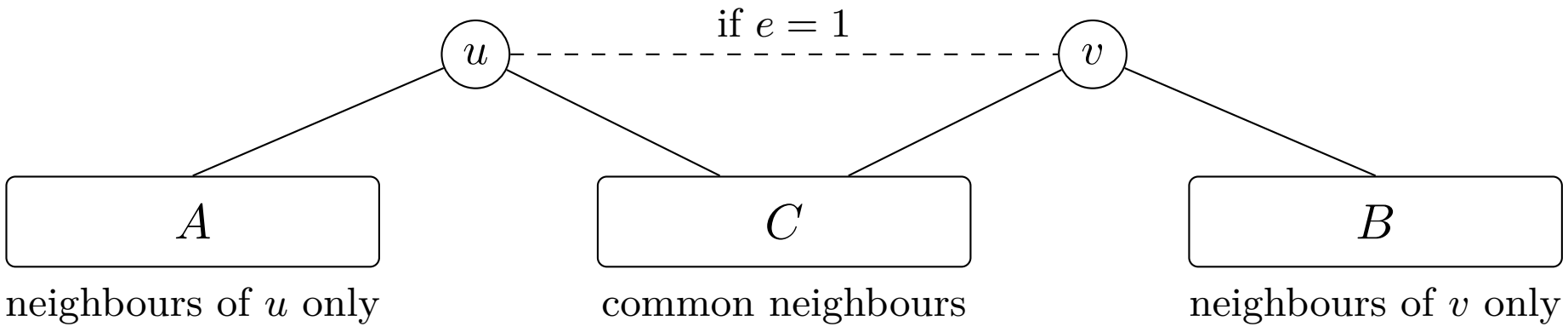

Let $u,v$ be vertices with $d_u>d_v$. Put $e=\bone_{uv\in E}$ and, excluding $u$ and $v$ themselves, partition their neighbours into
\begin{equation}\label{eq:ABC}
 A=N(u)\setminus(N(v)\cup\{v\}),\qquad B=N(v)\setminus(N(u)\cup\{u\}),\qquad C=N(u)\cap N(v);
\end{equation}
see \cref{fig:abc}. Thus $|A|=d_u-e-|C|$ and $|B|=d_v-e-|C|$.

With $R=R_{uv}$ and $g$ as in \eqref{eq:gdef} we use the difference of the two side probabilities of \cref{lem:side},
\begin{equation}\label{eq:hdef}
 h_i=1-\frac{2g_i}{R}=\frac{R_{vi}-R_{ui}}{R},\qquad \theta=\max_{i\ne u,v}h_i ,
\end{equation}
so that $h_u=1$, $h_v=-1$ and $h$ is harmonic away from $u,v$.

\begin{lemma}\label{lem:transfer}
Let $u,v$ be vertices with $d_u>d_v$. Then
\begin{equation}\label{eq:gapsum}
 \begin{gathered}
 \sum_{i\in N(u)}h_i=d_u-\frac2R,\qquad\sum_{i\in N(v)}h_i=\frac2R-d_v,\\
 d_u-d_v=\sum_{i\in A}h_i+\sum_{i\in B}h_i+2\sum_{i\in C}h_i\le(d_u+d_v-2e)\,\theta .
 \end{gathered}
\end{equation}
For every $i\in A$ the relative gain of the transfer $ui\to vi$ is $R(1-R_{ui})-2g_i+g_i^2$, so that
\begin{equation}\label{eq:transferg}
 R\,(1-R_{ui})\le2g_i-g_i^2 .
\end{equation}
Moreover $\theta>0$, the maximum $\theta$ is attained at some $i\in A$, and for this $i$
\begin{equation}\label{eq:theta}
 \theta+\frac{R(1-\theta)^2}{4}\le R_{ui}.
\end{equation}
\end{lemma}

\begin{proof}
The first two identities are \eqref{eq:sumsg} rewritten in terms of $h$. Adding them, the contributions $h_v=-1$ to the first sum and $h_u=1$ to the second cancel if $e=1$, and the common neighbours are counted twice. Each of the $|A|+|B|+2|C|=d_u+d_v-2e$ terms is at most $\theta$. As $d_u>d_v$ this gives $\theta>0$.

For $i\in A$ the pair $vi$ is a non-edge. Since $b_{vi}=b_{ui}-b_{uv}$ we have $\ip{b_{ui}}{b_{vi}}=R_{ui}-g_i$ and $R_{vi}=R_{ui}+R-2g_i$, and \eqref{eq:exchange} gives the relative gain
\[
 (1-R_{ui})(R_{ui}+R-2g_i)-R_{ui}+(R_{ui}-g_i)^2=R(1-R_{ui})-2g_i+g_i^2 ,
\]
which is at most zero. Finally $\theta>0$ means that the minimum of $g$ outside $\{u,v\}$ is below $R/2$. By \cref{lem:minprinciple} it is attained at a neighbour $i$ of $u$ not adjacent to $v$, that is, at some $i\in A$. Substituting $g_i=R(1-\theta)/2$ in \eqref{eq:transferg} and dividing by $R$ gives \eqref{eq:theta}.
\end{proof}

To see where the threshold lies, fix a gap $\gamma=a-b$ and let $a$ grow. For $d_u=a$, $d_v=b$, \eqref{eq:gapsum} requires $\theta\ge\gamma/(2a)$ to leading order. Since $R\ge2/(a+1)$ by \cref{cor:lower} and $R_{ui}\le K_a$, the leading terms of the two sides of \eqref{eq:theta} are $(\gamma+1)/(2a)$ and $2/a$. They tie at $\gamma=3$, so the exact remainders are needed.

\begin{proposition}\label{prop:gap3}
We have $a-b\le2$.
\end{proposition}

\begin{proof}
Suppose $a\ge b+3$; then $a\ge5$ since $b\ge2$. Let $d_u=a$ and $d_v=b$. By \eqref{eq:gapsum}, $\theta\ge(a-b)/(a+b-2e)$, and the right side is at least
\[
 m_e:=\frac3{2a-3-2e}
\]
because $b\le a-3$. By \cref{cor:lower}, $R\ge t_e$ with
\[
 t_0=\frac1a+\frac1{a-3},\qquad t_1=\frac2a ;
\]
for $e=1$ we used $(a+b-2)/(ab-1)\ge2/a$, which is equivalent to $a(a-b-2)+2\ge0$. The function $(s,t)\mapsto s+t(1-s)^2/4$ is non-decreasing in $t$ and, for $0\le t\le2$, non-decreasing in $s\ge0$. As $t_e\le2$, \eqref{eq:theta} and \cref{prop:edge} give
\[
 m_e+\frac{t_e(1-m_e)^2}{4}\le\theta+\frac{R(1-\theta)^2}4\le R_{ui}\le K_a .
\]
But direct simplification gives
\begin{equation}\label{eq:gap3margin}
 m_e+\frac{t_e(1-m_e)^2}{4}-K_a=
 \begin{cases}
 \dfrac{a-3}{a(a-2)(2a-3)}&(e=0),\\[2ex]
 \dfrac{(a-1)(5a-11)}{a(a-2)(2a-5)^2}&(e=1),
 \end{cases}
\end{equation}
and both values are positive. This contradiction proves the proposition.
\end{proof}

Only single-edge replacements have been used so far.

\section{A degree gap of two}\label{sec:gap2}

\begin{convention}\label{conv:gap2}
From now on we assume, towards a contradiction, that $a=b+2$. Every degree is $b$, $b+1$ or $b+2$. A vertex of degree $a$ is called \emph{high}, a vertex of degree $b$ \emph{low}, and a pair consisting of a high and a low vertex an \emph{extreme pair}. For an extreme pair $(u,v)$ we always let $u$ be the high vertex and use $e$, $A$, $B$, $C$ from \eqref{eq:ABC}, with
\[
 c=|C|,\qquad \ell=|B|=b-e-c,\qquad k=|A|=a-e-c=\ell+2 .
\]
We put
\begin{equation}\label{eq:Kp0}
 K=K_a=\frac{2b+1}{ab},\qquad p_0=\frac{1-K}{a-1}=K-\frac1b,\qquad 2p_0-p_0^2=K(1-K).
\end{equation}
\end{convention}

The identities in \eqref{eq:Kp0} are immediate from $a=b+2$; the last one is the case $R=K_d$ of the computation in the proof of \cref{prop:edge}. The complete bipartite graph $K_{b,a}$ attains \eqref{eq:edgebound} on every edge. We shall show that even one edge between a high and a low vertex that lies in no triangle forces $G$ to be this graph.

\subsection{Two neighbours of a high vertex}
\begin{lemma}\label{lem:twonbrs}
Let $u$ be a high vertex and let $i,j\in N(u)$ be distinct and non-adjacent. Then
\begin{equation}\label{eq:twonbrs}
 R_{ij}\le\frac2b,\qquad\text{and}\qquad R_{ij}=\frac2b\ \Longrightarrow\ R_{ui}=R_{uj}=K .
\end{equation}
\end{lemma}

\begin{proof}
Use the notation \eqref{eq:row} and put $t=(r_i+r_j)/2$, so $t\le K$ by \cref{prop:edge}. The average of $r_iq_j$ and $r_jq_i$ equals $t-r_ir_j\ge t(1-t)$. Suppose $R_{ij}\ge2/b$. Then $0\le p_{ij}=t-R_{ij}/2\le t-1/b<1$, and \eqref{eq:rowmax} gives
\[
 0\le2p_{ij}-p_{ij}^2-t(1-t)\le2\Bigl(t-\frac1b\Bigr)-\Bigl(t-\frac1b\Bigr)^2-t(1-t)=\Bigl(1+\frac2b\Bigr)(t-K)\le0 .
\]
Hence equality holds throughout: $t=K$, so $r_i=r_j=K$, and $p_{ij}=t-1/b$, so $R_{ij}=2/b$.
\end{proof}

By \cref{cor:lower} two non-adjacent low vertices have ratio at least $2/b$; the lemma shows that at two neighbours of a high vertex this is also an upper bound.

\subsection{An extra label at the low end}
In the proof of \cref{cor:lower} all vertices other than $u,v$ received the same label. For an extreme pair this ignores the fact that the vertices of $B$ are not adjacent to $u$: their label can be moved towards that of $v$ without changing any term at $u$.

\begin{lemma}\label{lem:labelbound}
Let $(u,v)$ be an extreme pair and suppose that every vertex of $B$ has at most $D$ neighbours other than $v$. Put $J=c+\ell D/(1+D)$. Then
\begin{equation}\label{eq:labelbound}
 \frac1{R_{uv}}\le e+\frac{(a-e)J}{a-e+J} .
\end{equation}
In particular, if $e=1$ then
\begin{equation}\label{eq:Fbound}
 R_{uv}\ge\frac{F(c)}{1+F(c)},\qquad F(c)=\frac1{a-1}+\frac a{(b-1)(a-1)+c} .
\end{equation}
\end{lemma}

\begin{proof}
Take $\phi_u=0$, $\phi_v=1$, $\phi=t$ on $B$ and $\phi=s$ on all remaining vertices. The edge $uv$, if present, contributes $e$; the edges from $u$ to $A\cup C$ contribute $(a-e)s^2$; the edges from $v$ to $C$ and to $B$ contribute $c(1-s)^2$ and $\ell(1-t)^2$; an edge inside $B$ contributes nothing, and every other edge at a vertex of $B$ contributes $(t-s)^2$. All remaining edges join two vertices of label $s$. Hence
\[
 Q(\phi)\le e+(a-e)s^2+c(1-s)^2+\ell\bigl[(1-t)^2+D(t-s)^2\bigr].
\]
With $t=(1+Ds)/(1+D)$ the bracket becomes $D(1-s)^2/(1+D)$, so $Q(\phi)\le e+(a-e)s^2+J(1-s)^2$. Minimizing over $s$ and using \eqref{eq:variational} gives \eqref{eq:labelbound}. For $e=1$ take $D=a-1$. Then $J=\bigl((b-1)(a-1)+c\bigr)/a$, the right side of \eqref{eq:labelbound} is $1+1/F(c)$ with $F(c)=1/(a-1)+1/J$, and \eqref{eq:Fbound} follows.
\end{proof}

\subsection{The complete bipartite obstruction}
\begin{proposition}\label{prop:triangle}
Every adjacent extreme pair of $G$ has a common neighbour. Equivalently, every edge joining a high and a low vertex lies in a triangle.
\end{proposition}

\begin{proof}
Let $(u,v)$ be an adjacent extreme pair with $c=0$; then $\ell=b-1\ge1$ and $|A|=a-1$. A short computation gives $F(0)/(1+F(0))=K$, so \eqref{eq:Fbound} and \cref{prop:edge} give $R_{uv}=K$.

\emph{Step 1: $G$ contains $K_{b,a}$ with parts $B\cup\{u\}$ and $A\cup\{v\}$.} The labelling $\phi$ of \cref{lem:labelbound}, with the optimal $s=J/(a-1+J)$ and $t=(1+Ds)/(1+D)$, $D=a-1$, attains $Q(\phi)=1/R_{uv}$. By \cref{lem:variational} it equals $g/R_{uv}$ and is harmonic away from $u,v$; note $0<s<t<1$. Equality in the bound for $Q$ requires every vertex of $B$ to have exactly $a-1$ neighbours of label $s$. Such a neighbour lies in $A$: a vertex outside $A\cup B\cup\{u,v\}$ adjacent to a vertex of $B$ would have label $s$, a neighbour of larger label $t$ and no neighbour of smaller label, since it is not adjacent to $u$; this contradicts harmonicity. As $|A|=a-1$, every vertex of $B$ is adjacent to every vertex of $A$. Together with the edges at $u$ and $v$ this is the claimed subgraph. All vertices of $B\cup\{u\}$ now have degree $a$ and $v$ has degree $b$, so every further edge of $G$ has both ends in $A$ or outside the subgraph.

\emph{Step 2: $G=K_{b,a}$.} By the equality statement of \cref{prop:edge}, $R_{uj}=K$ for every $j\in A$, which is the value of the same ratio in $K_{b,a}$ alone. Fix $j\in A$ and compare the two minima in \eqref{eq:variational} for the pair $(u,j)$, in $G$ and in the subgraph $K_{b,a}$. For any labelling, $Q_G$ is $Q_{K_{b,a}}$ of its restriction plus the contribution of the additional edges, so equality of the minima forces the minimizing labelling of $G$ to restrict to that of $K_{b,a}$ and to be constant along every additional edge. In $K_{b,a}$ the minimizing labelling is $1$ at $j$ and strictly less than $1$ at every other $j'\in A$, because $j'$ is the average of its neighbours, among them $u$ with label $0$. Hence there is no path from $j$ to another vertex of $A$ all of whose edges lie outside the subgraph. An additional edge inside $A$ is such a path. A component of $G$ minus the vertices of the subgraph can only be attached to $A$, and it is attached to at least two vertices of $A$ because $G$ has no cut vertex (\cref{lem:cut}); this again gives such a path. Therefore $G=K_{b,a}$.

\emph{Step 3: $K_{b,b+2}$ is not a maximizer.} The non-zero Laplacian eigenvalues of $K_{s,t}$ are $s$, $t$, $s+t$ with multiplicities $t-1$, $s-1$, $1$, so Kirchhoff's theorem gives $\tau(K_{s,t})=s^{t-1}t^{s-1}$. The graph $K_{b+1,b+1}$ minus an edge has the same order $2b+2$ and size $b(b+2)$ as $K_{b,b+2}$. Each edge of $K_{b+1,b+1}$ has inclusion probability $(2b+1)/(b+1)^2$, so by \eqref{eq:addelete} the tree count after deleting one edge is
\[
 (b+1)^{2b}\Bigl(1-\frac{2b+1}{(b+1)^2}\Bigr)=b^2(b+1)^{2b-2}>b^2\bigl[b(b+2)\bigr]^{b-1}=\tau(K_{b,b+2}).
\]
This contradicts the maximality of $G$.
\end{proof}

\begin{remark}[Single replacements cannot detect this]\label{rem:single}
Every single replacement in $K_{b,b+2}$ has gain at most zero. Indeed, a non-edge $f$ lies inside a part, whose vertices have a common degree $d\in\{b,a\}$ and the same neighbours, so $b_f$ is an eigenvector of $L$ with eigenvalue $d$. Thus $R_f=2/d$ and $|\ip{b_e}{b_f}|\le1/d$ for every edge $e$, with equality when $e$ and $f$ share a vertex. By \eqref{eq:exchange} and $R_e=K$ the gain is at most
\[
 (1-K)\frac2d-K+\frac1{d^2}\le(1-K)\frac2b-K+\frac1{b^2}=0 .
\]
A transfer from a high vertex to a low one attains zero. For $b=2$ this is the tie at $32$ trees, and Step~3 is the comparison with $36$, described in \cref{sec:intro}.
\end{remark}

\begin{corollary}[Clique property]\label{cor:clique}
The low neighbours of a high vertex are pairwise adjacent.
\end{corollary}

\begin{proof}
Let $i,j$ be distinct non-adjacent low neighbours of a high vertex $u$. Then $R_{ij}\ge2/b$ by \cref{cor:lower}, so \cref{lem:twonbrs} gives $R_{ui}=K$. By \cref{prop:edge} the edge $ui$ lies in no triangle, contradicting \cref{prop:triangle} for the adjacent extreme pair $(u,i)$.
\end{proof}

\subsection{Minimum degree two: no adjacent extreme pair}
\begin{lemma}\label{lem:b2adjacent}
If $b=2$ (so $a=4$), then no high vertex is adjacent to a low vertex.
\end{lemma}

\begin{proof}
Let $(u,v)$ be an adjacent extreme pair. By \cref{prop:triangle}, $c\ge1$, so $\ell=b-1-c$ forces $c=1$, $B=\emptyset$ and $|A|=2$. Let $C=\{x\}$. With $h$ and $\theta$ as in \eqref{eq:hdef}, $h_u+h_v=0$, so averaging at $x$ gives $d_xh_x\le(d_x-2)\theta$ and $h_x\le\theta/2$ because $d_x\le4$ and $\theta>0$. Now \eqref{eq:gapsum} gives $2\le2\theta+2h_x\le3\theta$, whereas \eqref{eq:theta} and \cref{prop:edge} give
\begin{equation}\label{eq:b2theta}
 \theta\le K_4=\tfrac58<\tfrac23 ,
\end{equation}
a contradiction.
\end{proof}

\section{Minimum degree two}\label{sec:mindeg2}

\begin{proposition}\label{prop:mindeg2}
If $a=b+2$, then $b\ge3$.
\end{proposition}

The proof uses a tie: an edit that does not change the tree count produces another maximizer, to which the previous results apply.

\begin{proof}
Suppose $b=2$ and $a=4$. Among all maximizers $G'$ for the given $n$ and $m$ with $\Delta(G')=4$ and $\delta(G')=2$, and all pairs of vertices of degrees four and two in $G'$, choose the graph, which we again call $G$, and the pair $(u,v)$, with $d_u=4$ and $d_v=2$, so that the distance between $u$ and $v$ is minimum. By \cref{lem:b2adjacent} this distance is at least two. Note that every maximizer with a vertex of degree two has minimum degree two by \cref{lem:cut} and maximum degree at most four by \cref{prop:gap3}. We shall produce a maximizer and a pair of degrees four and two at smaller distance, or an adjacent such pair, which is a contradiction.

Fix a shortest $u,v$ path. Let $y$ be the predecessor of $v$ on it and let $x$ be the other neighbour of $v$. By \cref{lem:b2adjacent} both $x$ and $y$ have degree at most three. Put $s=R_{xy}$. In the notation \eqref{eq:row} at the vertex $v$, \eqref{eq:rowsum} gives $p_{xy}=1-R_{vx}=1-R_{vy}$, and then $p_{xy}=\frac12(R_{vx}+R_{vy}-s)$ gives
\begin{equation}\label{eq:b2rho}
 R_{vx}=R_{vy}=\frac12+\frac s4 .
\end{equation}

\emph{Case 1: $x$ and $y$ are adjacent.} Let $z$ be the predecessor of $y$ on the path. Then $z\ne x$, since otherwise the path could be shortened, so $N(y)=\{v,x,z\}$; also $zv\notin E$. As $x,y$ are adjacent with degrees at most three, $s\ge1/2$ by \cref{cor:lower}. Use the notation \eqref{eq:row} at the vertex $y$, so that $r_v=\frac12+\frac s4$ and $r_x=s$. By \eqref{eq:b2rho}, $p_{xv}=\frac12(r_x+r_v-R_{xv})=s/2$, and \eqref{eq:rowsum} for the row of $v$ gives $p_{zv}=1-r_v-p_{xv}=\frac12-\frac{3s}4$. The function $i\mapsto p_{iz}=\ip{b_{yi}}{b_{yz}}$ is harmonic at $v$ (\cref{lem:harmonic} for the pair $(y,z)$) and vanishes at $y$, so $p_{vz}=p_{xz}/2$. Hence
\[
 p_{zv}=\frac12-\frac{3s}4,\qquad p_{zx}=2p_{zv},\qquad r_z=1-p_{zv}-p_{zx}=1-3p_{zv}.
\]
By \cref{lem:row} the relative gain of the replacement $yv\to zv$ is
\[
 r_z(1-r_v)-2p_{zv}+p_{zv}^2=2s-1\ge0 .
\]
So $G-yv+zv$ is again a maximizer. In $G$ the vertex $z$ had degree at least three: this is clear if $z=u$, and otherwise $z$ has degree three because a degree of two or four would give a pair of degrees four and two at smaller distance than $(u,v)$. In the new graph $z$ has degree at least four and is adjacent to $v$, which still has degree two. This contradicts \cref{prop:gap3} if $z$ has degree five and \cref{lem:b2adjacent} if it has degree four.

\emph{Case 2: $x$ and $y$ are not adjacent.} Now $s\ge2/3$ by \cref{cor:lower}, so $R_{vx}\ge2/3$ by \eqref{eq:b2rho}. Let $i$ be the successor of $u$ on the path. Use the notation \eqref{eq:row} at $u$ and choose $j\in N(u)\setminus\{i\}$ with $3p_{ij}\le1-r_i$, which is possible by \eqref{eq:rowsum}. Neither $i$ nor $j$ equals $v$.

Contract the edge $vx$ and call the merged vertex $x$. The result $H$ is a simple graph because $xy\notin E$, and $\tau(H)=R_{vx}\tau(G)$ by \eqref{eq:contraction}. Now build $G^*$ from $H$ by deleting the edges $ui$, $uj$ and adding a new vertex, again called $v$, adjacent to $u$, $i$ and $j$. Then $G^*$ is a simple graph with $n$ vertices and $m$ edges, also when $i$ or $j$ belongs to $\{x,y\}$. Put $Y=b_{ui}+b_{uj}$. We claim
\begin{equation}\label{eq:split}
 \frac{\tau(G^*)}{\tau(G)}=R_{vx}\bigl(3-\norm{\bar Y}_H^2\bigr)\ge R_{vx}\bigl(3-r_i-r_j-2p_{ij}\bigr).
\end{equation}
Indeed, delete the row and column of $u$ from the Laplacian of $G^*$. The block of the vertices other than $v$ is the reduced Laplacian of $H$, since each of $i,j$ lost the neighbour $u$ and gained the neighbour $v$; the diagonal entry at $v$ is $3$; and the column of $v$ is the restriction of $\bar Y$. Taking the Schur complement of the first block gives $\tau(G^*)=\tau(H)\bigl(3-\norm{\bar Y}_H^2\bigr)$, and the inequality is \eqref{eq:contraction} together with $\norm Y^2=r_i+r_j+2p_{ij}$.

By maximality the ratio \eqref{eq:split} is at most one. With $R_{vx}\ge2/3$, the choice of $j$ and \cref{prop:edge} this gives
\[
 \frac32\le r_i+r_j+2p_{ij}\le\frac{r_i}3+r_j+\frac23\le\frac13\cdot\frac58+\frac58+\frac23=\frac32 .
\]
Hence $r_i=r_j=5/8$, $p_{ij}=1/8$ and $R_{ij}=1$. In $G$ the pair $ij$ is a non-edge, by the equality statement of \cref{prop:edge} for the edge $ui$, and by \cref{lem:row} the replacement $uj\to ij$ has relative gain $r_iq_j-2p_{ij}+p_{ij}^2=0$. So $G-uj+ij$ is a maximizer. In $G$ the vertex $i$ had degree three: it is adjacent to $u$, so it is not low by \cref{lem:b2adjacent}, and it is not high by the minimality of the distance. In $G-uj+ij$ it has degree four, $v$ still has degree two, and the part of the path from $i$ to $v$ is intact. This pair is closer than $(u,v)$, the desired contradiction.
\end{proof}

\section{The switch inequality}\label{sec:switch}

By \cref{prop:gap3,prop:mindeg2} we have $a=b+2$ and $b\ge3$. The estimate of this section will be applied not only to an extreme pair but also to two neighbours of a high vertex. We therefore prove it for \emph{arbitrary} distinct vertices $s,t$ of degrees $i\ge j$, including the case $i=j$.

Put $f=\bone_{st\in E}$, let $r$ be the number of common neighbours of $s$ and $t$, and let
\[
 A'=N(s)\setminus(N(t)\cup\{t\}),\qquad B'=N(t)\setminus(N(s)\cup\{s\})
\]
be the sets of private neighbours, so $|A'|=i-f-r$ and $|B'|=j-f-r$. Write $R=R_{st}$ and
\begin{equation}\label{eq:Ddef}
 D_x=R_{tx}-R_{sx}\qquad(x\in V).
\end{equation}
In the notation of \eqref{eq:gdef} and \eqref{eq:hdef} for the pair $(s,t)$ we have $D_x=R-2g_x=Rh_x$.

\begin{lemma}\label{lem:Didentity}
For all distinct vertices $s,t$,
\begin{equation}\label{eq:Didentity}
 (i+j+2f)R-4=\sum_{x\in A'}D_x-\sum_{y\in B'}D_y .
\end{equation}
\end{lemma}

\begin{proof}
By \eqref{eq:sumsg}, $\sum_{x\in N(s)}D_x=iR-2$ and $\sum_{x\in N(t)}D_x=2-jR$. In \cref{sec:gap3} we added these sums; here we subtract them, so that the common neighbours cancel. If $f=1$ the first sum contains $D_t=-R$ and the second contains $D_s=R$, which together contribute $-2fR$ to the difference.
\end{proof}

\begin{figure}[ht]
\centering
\begin{tikzpicture}[x=1cm,y=1cm]
 \node[vx](s) at(0,0){$s$}; \node[vx](t) at(3,0){$t$}; \node[vx](x) at(1.5,-1.2){$x$};
 \draw[del](s)--(x); \draw[ins](t)--(x);
 \node[lab] at(1.5,-1.9) {transfer $sx\to tx$};
 \node[vx](a) at(6.6,0){$s$}; \node[vx](b) at(9.6,0){$t$};
 \node[vx](p) at(6.6,-1.2){$x$}; \node[vx](q) at(9.6,-1.2){$y$};
 \draw[del](a)--(p) (b)--(q);
 \draw[ins](a)--(q); \draw[ins,preaction={draw=white,line width=4pt}](b)--(p);
 \node[lab] at(8.1,-1.9) {switch $sx,ty\to tx,sy$};
\end{tikzpicture}
\caption{A transfer changes two degrees; a switch preserves all degrees. Dashed edges are deleted and bold edges inserted.}\label{fig:switch}
\end{figure}
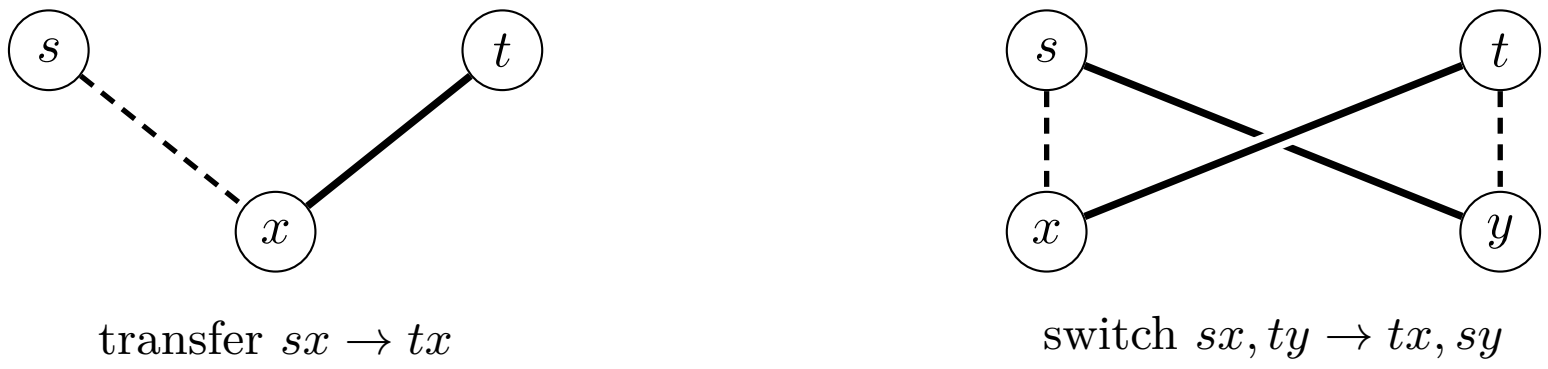

The identity suggests matching the terms on the right. A switch controls exactly a difference $D_x-D_y$; see \cref{fig:switch}.

\begin{lemma}\label{lem:transferswitch}
Let $s,t$ be distinct vertices.
\begin{enumerate}
\item For every $x\in A'$,
\begin{equation}\label{eq:transfer}
 D_x+\frac{(R-D_x)^2}{4}\le R\,R_{sx}.
\end{equation}
\item For every $x\in A'$ and $y\in B'$,
\begin{equation}\label{eq:switch}
 D_x-D_y+\frac{(D_x-D_y)^2}{4}\le R\,R_{xy}.
\end{equation}
\end{enumerate}
\end{lemma}

\begin{proof}
(i) This is \eqref{eq:transferg} for the pair $(s,t)$, whose proof did not use the degrees, rewritten with $g_x=(R-D_x)/2$.

(ii) The graph $G-sx-ty+tx+sy$ is simple with $n$ vertices and $m$ edges, because $x$ and $y$ are private neighbours. The quadratic form of the change in $L$ is
\[
 (\phi_t-\phi_x)^2+(\phi_s-\phi_y)^2-(\phi_s-\phi_x)^2-(\phi_t-\phi_y)^2=2(\phi_s-\phi_t)(\phi_x-\phi_y),
\]
so the change is $b_{st}b_{xy}\tr+b_{xy}b_{st}\tr$. As in the proof of \cref{lem:exchange}, the ratio of the new tree count to the old one is
\[
 \det\begin{pmatrix}1+\ip{b_{st}}{b_{xy}}&R_{xy}\\ R&1+\ip{b_{st}}{b_{xy}}\end{pmatrix}
 =\bigl(1+\ip{b_{st}}{b_{xy}}\bigr)^2-RR_{xy},
\]
and it is at most one. Finally $b_{xy}=b_{sy}-b_{sx}$ and \eqref{eq:Rnorm} give $\ip{b_{st}}{b_{xy}}=g_y-g_x=(D_x-D_y)/2$.
\end{proof}

\begin{proposition}[Switch inequality]\label{prop:switch}
Let $s,t$ be distinct vertices of degrees $i\ge j$, with adjacency $f$ and at least $r$ common neighbours. Let $M$ be an upper bound for $R_{xy}$ over all $x\in N(s)$, $y\in N(t)$, $x\ne y$, and let $E\le1$ be an upper bound for $R_{sx}$ over $x\in N(s)$. Then $R=R_{st}$ satisfies
\begin{equation}\label{eq:switchineq}
 (i+j+2f)R-4\le2(j-f-r)\bigl(\sqrt{1+RM}-1\bigr)+(i-j)\Bigl(RE-\frac{R^2(1-E)^2}{4}\Bigr).
\end{equation}
\end{proposition}

\begin{proof}
It suffices to treat the case where $r$ is the exact number of common neighbours, since the first term on the right does not increase with $r$. Choose an injection of $B'$ into $A'$; it leaves $i-j$ elements of $A'$ unmatched. All inequalities of \cref{lem:transferswitch} are comparisons with the same graph $G$, so they may be added even though the corresponding moves share endpoints. For a matched pair $(x,y)$, \eqref{eq:switch} reads $(1+(D_x-D_y)/2)^2\le1+RR_{xy}\le1+RM$, hence $D_x-D_y\le2(\sqrt{1+RM}-1)$. For an unmatched $x$, \eqref{eq:transfer} first gives $D_x\le RE$, so $R-D_x\ge R(1-E)\ge0$, and then $D_x\le RE-R^2(1-E)^2/4$. Summing in \eqref{eq:Didentity} gives \eqref{eq:switchineq}.
\end{proof}

Each additional common neighbour removes one switch term on the right of \eqref{eq:switchineq}. A vertex adjacent to many members of a set therefore improves the bound simultaneously for many pairs in that set: a vertex with $t$ neighbours in the set is a common neighbour of $t(t-1)$ ordered pairs. This multiplicity drives the rest of the proof.

\section{Choosing the extreme pair}\label{sec:choice}

\subsection{Bounds valid for all pairs}
Put
\begin{equation}\label{eq:Mdef}
 M=\frac K{1-K}=\frac{2b+1}{b^2-1}.
\end{equation}

\begin{lemma}\label{lem:allpairs}
Assume $a=b+2$ and $b\ge3$.
\begin{enumerate}
\item $R_{xy}\le M$ for all pairs of distinct vertices $x,y$.
\item $R_{xy}\le2/b<M$ for every edge $xy$.
\item $R_{ij}\le2/b$ for all distinct $i,j$ in the neighbourhood of a high vertex.
\end{enumerate}
\end{lemma}

\begin{proof}
Let $e$ be an edge at a high vertex and $f$ a non-edge. Dropping the square in \eqref{eq:optimal} gives $R_f\le r_e/(1-r_e)\le K/(1-K)=M$ by \cref{prop:edge}. An edge $xy$ has an end of degree $d\ge b\ge3$, so $R_{xy}\le K_d\le K_b=:M_0$, as $K_d$ is decreasing. Since
\[
 M_0-M=\frac3{b(b-2)(b^2-1)}>0 ,
\]
$M_0$ bounds $R_{xy}$ for all pairs. Now apply \cref{prop:switch} to an edge $st$ with $M_0$ in place of $M$, with $E=1$ and $r=0$, and use $2(\sqrt{1+RM_0}-1)\le RM_0$. This gives
\[
 \bigl(2j+2-(j-1)M_0\bigr)R\le4 .
\]
The coefficient is non-decreasing in $j\ge b$ because $M_0\le1$, and $(b-1)M_0=(b-1)(2b-3)/(b(b-2))\le2$ for $b\ge3$; so it is at least $2b$ and $R\le2/b$. Also $M-2/b=(b+2)/(b(b^2-1))>0$. This proves (ii) and completes (i). Part (iii) follows from (ii) for adjacent $i,j$ and from \cref{lem:twonbrs} otherwise.
\end{proof}

\subsection{The two cases}
\begin{definition}\label{def:modes}
Assume $a=b+2$ and $b\ge3$. We choose an extreme pair $(u,v)$ as follows and keep it fixed.
\begin{itemize}[leftmargin=2.2em]
\item \emph{Case \modeM\ (adjacent).} Some high vertex is adjacent to some low vertex. Among all adjacent extreme pairs choose $(u,v)$ with the minimum number $c$ of common neighbours. Here $e=1$.
\item \emph{Case \modeN\ (non-adjacent).} No high vertex is adjacent to a low vertex. Among all extreme pairs choose $(u,v)$ with the maximum number $c$ of common neighbours. Here $e=0$.
\end{itemize}
We write $R=R_{uv}$ and use $A$, $B$, $C$, $c$, $\ell$, $k$ as in \cref{conv:gap2}, and $q=b+1$.
\end{definition}

\begin{lemma}\label{lem:modes}
With the choice of \cref{def:modes}:
\begin{enumerate}
\item In case \modeM, $c\ge1$; every vertex of $A$ has degree at least $q$; and every high vertex $s\in B$ has at least $c$ neighbours in $B\cup C$.
\item In case \modeN, every vertex of $A$ has degree at least $q$, every vertex of $B$ has degree at most $q$, and every vertex of $C$ has degree exactly $q$. If $c=0$, then no high vertex and low vertex of $G$ have a common neighbour; in particular every neighbour of a vertex of $A$ has degree at least $q$. Moreover
\begin{equation}\label{eq:RlowerN}
 R\ge\frac1a+\frac{b+1}{b^2+c}.
\end{equation}
\end{enumerate}
\end{lemma}

\begin{proof}
(i) $c\ge1$ is \cref{prop:triangle}. A low vertex $i\in A$ would be a low neighbour of $u$ not adjacent to the low neighbour $v$ of $u$, contradicting \cref{cor:clique}. If $s\in B$ is high, then $(s,v)$ is an adjacent extreme pair and has at least $c$ common neighbours by the choice of $(u,v)$; they lie in $N(v)\setminus\{u\}=B\cup C$ because $s$ is not adjacent to $u$.

(ii) The degree statements hold because neighbours of the high vertex $u$ are not low and neighbours of the low vertex $v$ are not high. If $c=0$, the maximal choice of $c$ shows that no extreme pair has a common neighbour; a low neighbour $w$ of a vertex $i\in A$ would make $i$ a common neighbour of the extreme pair $(u,w)$. Finally, every vertex of $B$ has at most $b$ neighbours other than $v$, so \cref{lem:labelbound} applies with $e=0$ and $D=b$. Then $J=(b^2+c)/(b+1)$ and \eqref{eq:labelbound} reads $1/R\le aJ/(a+J)$, which is \eqref{eq:RlowerN}.
\end{proof}

\subsection{The low vertex has a private neighbour}
\begin{lemma}\label{lem:Bnonempty}
Assume $a=b+2$ and $b\ge3$. For every extreme pair, $B\ne\emptyset$. Consequently the pair of \cref{def:modes} satisfies
\begin{equation}\label{eq:crange}
 e\le c<b-e,\qquad \ell\ge1,\qquad k=\ell+2\ge3 .
\end{equation}
\end{lemma}

\begin{proof}
Suppose $B=\emptyset$, so $A=\{i,j\}$ has two elements. There are then two transfers and no switches; keeping the two transfer inequalities separate will show that $i$ and $j$ are not connected in $G-\{u,v\}$.

Let $H$ be the inverse of the principal submatrix of $L$ on $V\setminus\{u,v\}$. This submatrix is positive definite, because $G$ is connected, and its off-diagonal entries are non-positive; hence the entries of $H$ are non-negative, and $H_{xx}\ge1/d_x$ for every $x$, as $(A^{-1})_{xx}\ge1/A_{xx}$ for any positive definite matrix $A$. Let $h$ be as in \eqref{eq:hdef}. Since $h$ is harmonic off $\{u,v\}$ with $h_u=1$, $h_v=-1$, its restriction to $V\setminus\{u,v\}$ is $H(\bone_{N(u)}-\bone_{N(v)})=H\bone_A$, because $B=\emptyset$; in particular $h\ge0$ there, and
\[
 h_i=H_{ii}+H_{ij}.
\]
On the other hand the inverse of the Laplacian reduced at $u$ has entries $\ip{b_{ux}}{b_{uy}}$; its entries at $i,j$ are $p_{ij}$ in the notation \eqref{eq:row}, and its column at $v$ is $g$. Passing to the Schur complement at $v$ gives
\begin{equation}\label{eq:schur}
 H_{xy}=\ip{b_{ux}}{b_{uy}}-\frac{g_xg_y}{R},\qquad\text{so}\qquad
 H_{ij}=p_{ij}-\frac{R(1-h_i)(1-h_j)}4,\quad H_{ii}=R_{ui}-\frac{R(1-h_i)^2}4 .
\end{equation}
Now \eqref{eq:transfer} for the pair $(u,v)$ and $x=i$ says exactly $h_i\le H_{ii}$. As $h_i=H_{ii}+H_{ij}$ and $H_{ij}\ge0$, we get $H_{ij}=0$ and $h_i=H_{ii}\ge1/d_i\ge1/a$; likewise $h_j\ge1/a$. In particular $i$ and $j$ are not adjacent. By \eqref{eq:gapsum}, $2/R=b+e+\sum_{x\in C}h_x\ge b$. Therefore, by \eqref{eq:schur},
\[
 2p_{ij}=\frac{R(1-h_i)(1-h_j)}2\le\frac1b\Bigl(1-\frac1a\Bigr)^2=\frac{(b+1)^2}{b(b+2)^2}.
\]
In the other direction, \eqref{eq:rowmax} gives $2p_{ij}\ge\max\{r_iq_j,r_jq_i\}\ge r_i(1-r_i)$ if, say, $r_i\ge r_j$. By \cref{cor:lower} and \cref{lem:allpairs}, $2/(b+3)\le r_i\le2/b$, and $x(1-x)$ is concave with value at $2/b$ not smaller than its value at $2/(b+3)$ when $b\ge3$. Hence
\[
 \frac{(b+1)^2}{b(b+2)^2}\ \ge\ 2p_{ij}\ \ge\ r_i(1-r_i)\ \ge\ \frac{2(b+1)}{(b+3)^2}.
\]
This is impossible, since $2b(b+2)^2-(b+1)(b+3)^2=b^3+b^2-7b-9>0$ for $b\ge3$. Hence $B\ne\emptyset$, that is, $c<b-e$. The inequality $e\le c$ is trivial in case \modeN\ and is \cref{lem:modes}(i) in case \modeM.
\end{proof}

\section{A worked case: disjoint neighbourhoods at degrees four and six}\label{sec:example}

Before setting up the general inequality we treat one case by hand. It is covered again by the computation of \cref{sec:small} and is not needed for the proof of \cref{thm:main}, but it shows how the transfer and switch inequalities are combined, and why the number of edges between $A$ and $B$ must be kept on both sides.

\begin{proposition}\label{prop:example}
Case \modeN\ with $b=4$ and $c=0$ does not occur.
\end{proposition}

\begin{proof}
Here $a=6$, $N(u)=A$ has six vertices, each of degree five or six, and $N(v)=B$ has four vertices, each of degree at most five (\cref{lem:modes}). Let $T$ be the number of edges between $A$ and $B$ and let $H$ be the number of vertices of degree six in $A$. Each vertex of $B$ has at most four neighbours other than $v$, so $T\le16$. We bound the quantity
\[
 D=\frac1{30}\sum_{\substack{i,j\in A\\ i\ne j}}R_{ij}
\]
from both sides. Increasing $T$ weakens the lower bound, but the same edges force pairs in $A$ to share neighbours, which improves the upper bound.

\emph{Lower bound from transfers.} Let $U$ be the mean of $R_{ui}$ over $i\in A$. Summing \eqref{eq:rowR} over $i\in A$ gives $30D=72U-12$, that is, $D=2(6U-1)/5$. By \eqref{eq:sumsg} the mean of $g_i$ over $A$ is $1/6$. Averaging \eqref{eq:transferg} over $A$ and using the concavity of $x\mapsto2x-x^2$ gives $R(1-U)\le2\cdot\frac16-\frac1{36}=\frac{11}{36}$, hence
\[
 D\ge2-\frac{11}{15R}.
\]
To bound $1/R$ we use \cref{lem:variational} with the labels $0,10,14,29$ on $u$, $A$, $B$, $v$ and $11$ on all other vertices. The six edges at $u$ contribute $6\cdot10^2$ and the four edges at $v$ contribute $4\cdot15^2$. An edge between $A$ and $B$ contributes $16$. The degrees in $A$ sum to $30+H$, so at most $24+H-T$ edges join $A$ to the other vertices, each contributing $1$; the degrees in $B$ sum to at most $20$, so at most $16-T$ edges join $B$ to the other vertices, each contributing $9$. All other edges contribute zero. After scaling,
\begin{equation}\label{eq:exlower}
 \frac{29^2}R\le6\cdot10^2+4\cdot15^2+16T+(24+H-T)+9(16-T)=1668+6T+H .
\end{equation}
Only the differences of the labels matter; the choice $11$ leaves the small coefficient $16-1-9=6$ on $T$, which will nearly cancel the slope coming from the count of common neighbours below.

\emph{A bound for pairs of large degree.} Let $s,t$ be any two distinct vertices of degrees $i\ge j\ge5$ and put $S=R_{st}$. Here $M=3/5$ by \eqref{eq:Mdef}. \Cref{prop:switch} with $E=1$ and $r=0$ gives $2jS-4\le2j(\sqrt{1+3S/5}-1)$, so $S+\frac35\le S+1-\frac2j\le\sqrt{1+3S/5}$, and squaring gives
\begin{equation}\label{eq:ex59}
 S\le\tfrac59 ,
\end{equation}
because $(S+\frac35)^2-(1+\frac35S)$ is increasing in $S\ge0$ and positive at $S=\frac59$. By \cref{lem:modes}(ii) every neighbour of every vertex of $A$ has degree at least five. Hence, when \cref{prop:switch} is applied to two vertices of $A$, the bound $5/9$ may be used for all matched pairs.

\emph{Upper bound from switches.} Let $s,t\in A$ be distinct with degrees $i\ge j$, let $\kappa$ be their number of common neighbours (which includes $u$, so $\kappa\ge1$), and put $\eta=i+j-10\in\{0,1,2\}$ and $S=R_{st}$. We claim
\begin{equation}\label{eq:exP}
 S\le P:=\frac12-\frac{\kappa-1}{40}-\frac{\eta}{100}.
\end{equation}
If $\kappa=6$, then both degrees are six, $s$ and $t$ are not adjacent, and \eqref{eq:switchineq} gives $12S\le4$, so $S\le\frac13<P$. If $\kappa=1$ and $\eta=0$, then $S\le\frac12=P$ by \cref{lem:allpairs}(iii). In the remaining cases $\kappa\le5$. Apply \cref{prop:switch} with $M=5/9$ and $E=\frac12$, which is admissible by \cref{lem:allpairs}(ii), and drop the quadratic term and the two adjacency corrections. With $\psi(S)=\sqrt{1+5S/9}-1$ this gives $(i+j)S-4\le2(j-\kappa)\psi(S)+(i-j)S/2$. Since $i+j-(i-j)/2=10+\eta/2+(j-5)$ and $2\psi(S)\le S$,
\[
 \Bigl(10+\frac{\eta}2\Bigr)S-4\le2(5-\kappa)\,\psi(S).
\]
The left side has slope at least $10$ in $S$ and the right side has slope less than $10\cdot\frac5{18}$, so it suffices to show that at $S=P$ the left side is at least the right side. At $S=P$ the left side equals $(5-\kappa)/4+\eta(P/2-1/10)$, and $P\ge\frac15$. For $2\le\kappa\le5$ we have $P\le\frac12-\frac1{40}$, so $\psi(P)\le\frac18$ and the right side is at most $(5-\kappa)/4$. For $\kappa=1$ and $\eta\ge1$ the left side is at least $1+\frac7{50}$ while the right side is at most $8\psi(\frac12)\le8\cdot\frac5{36}$. This proves \eqref{eq:exP}.

\emph{Counting the same edges a second way.} Sum \eqref{eq:exP} over the $30$ ordered pairs in $A$. A vertex of $B$ with $m$ neighbours in $A$ is a common neighbour of $m(m-1)\ge6m-12$ ordered pairs, so $\sum(\kappa-1)\ge6T-48$; and $\sum\eta=10H$. Therefore
\[
 2-\frac{11\,(1668+6T+H)}{15\cdot841}\ \le\ D\ \le\ \frac{27}{50}-\frac T{200}-\frac H{300},
\]
where the left inequality combines the lower bound for $D$ with \eqref{eq:exlower}. The left side minus the right side is decreasing in $T$ and increasing in $H$, so it is smallest at $T=16$, $H=0$, where it equals $77/42050>0$. This is a contradiction.
\end{proof}

\section{One inequality in neighbourhood counts}\label{sec:master}

We return to the extreme pair $(u,v)$ of \cref{def:modes}; by \cref{lem:Bnonempty} it satisfies \eqref{eq:crange}. Throughout this section
\[
 q=b+1,\qquad v_0=b-e,\qquad \ell=|B|=v_0-c,\qquad k=|A|=\ell+2,\qquad R=R_{uv}.
\]
For a vertex $i$ put $X_i=e_i-e_u$, so that $g_i=\ip{X_v}{X_i}$ by \eqref{eq:Rnorm}. For a set $I$ of vertices we write $G_I=\sum_{i\in I}g_i$, and a bar denotes the mean over a set, for instance $\bar X_B=\frac1\ell\sum_{i\in B}X_i$ and $\bar d_I$ for the mean degree on $I$. The \emph{deficits}
\begin{equation}\label{eq:deficit}
 \xi_i=K-R_{ui}\quad(i\in N(u)),\qquad \Xi_A=\sum_{i\in A}\xi_i
\end{equation}
are non-negative by \cref{prop:edge}; they measure how far an edge at $u$ falls short of equality in the complete bipartite example.

\subsection{Summing the transfers}
\begin{lemma}\label{lem:source}
Let $L_*$, $h$, $d$ be real numbers with $0<L_*\le R$, $0\le h<1$ and $0\le d\le L_*$. Put $A_0=1-h+d$ and
\begin{equation}\label{eq:PtS}
 \begin{aligned}
 P&=k(1-K+d)+2A_0\Bigl(e+\frac{bc}{v_0}\Bigr)>0,\qquad t=\frac{A_0c\ell}{Pv_0},\\
 S&=\frac{2A_0(1+c/v_0)+k(h^2-dK)}P .
 \end{aligned}
\end{equation}
Let $D=\bar X_B-\bar X_C$ if $c>0$ and $D=0$ if $c=0$, and put $Z=\norm D^2$. Then
\begin{equation}\label{eq:source}
 \norm{X_v-tD}^2\le S+\frac{d\sum_{i\in A}R_{vi}-(L_*-d)\,\Xi_A}{P}+t^2Z .
\end{equation}
\end{lemma}

\begin{proof}
For $i\in A$, \eqref{eq:transferg} and $g_i^2\ge2hg_i-h^2$ give $R(1-K+\xi_i)\le2(1-h)g_i+h^2$. Since $R\xi_i\ge L_*\xi_i$, summing over $A$ gives
\begin{equation}\label{eq:sumA}
 k(1-K)R+L_*\Xi_A\le2(1-h)G_A+kh^2 .
\end{equation}
The polarization identity $R_{vi}=R_{ui}+R-2g_i$ gives
\begin{equation}\label{eq:XiA}
 \Xi_A=k(K+R)-2G_A-\sum_{i\in A}R_{vi}.
\end{equation}
Write $L_*\Xi_A=(L_*-d)\Xi_A+d\,\Xi_A$ in \eqref{eq:sumA} and substitute \eqref{eq:XiA} for the second part:
\[
 k(1-K+d)R\le2A_0G_A+k(h^2-dK)+d\sum_{i\in A}R_{vi}-(L_*-d)\Xi_A .
\]
By \eqref{eq:sumsg} at $u$, $G_A=1-eR-G_C$, so
\begin{equation}\label{eq:beforeGC}
 \bigl[k(1-K+d)+2A_0e\bigr]R+2A_0G_C\le2A_0+k(h^2-dK)+d\sum_{i\in A}R_{vi}-(L_*-d)\Xi_A .
\end{equation}
The remaining obstacle is $G_C$. By \eqref{eq:sumsg} at $v$, $G_B+G_C=bR-1$. This fixes the combined mean of $g$ over $B\cup C$, so the missing information is the difference of the two means, $\ip{X_v}{D}=G_B/\ell-G_C/c$. Solving,
\[
 G_C=\frac c{v_0}\bigl(bR-1-\ell\ip{X_v}{D}\bigr),
\]
which also holds for $c=0$. Substituting into \eqref{eq:beforeGC}, the left side becomes $P\bigl(R-2t\ip{X_v}{D}\bigr)-2A_0c/v_0$. Dividing by $P$ and adding $t^2Z$ to both sides completes the square, since $R=\norm{X_v}^2$.
\end{proof}

There are two ways of using the deficits. One can estimate $\Xi_A$ from below by counting common neighbours of pairs in $A$, as in \cref{sec:example}; this corresponds to $d=0$. Alternatively, \eqref{eq:XiA} trades $\Xi_A$ for $\sum_AR_{vi}$, and each edge from $i\in A$ to $B\cup C$ gives $v$ and $i$ another common neighbour, so that \cref{prop:switch} bounds this sum directly in terms of edge counts; this corresponds to $d=L_*$. The weight $d$ interpolates between the two. In \cref{sec:large} we take $d=L_*$, in case \modeN\ of \cref{sec:small} we take $d=0$, and in case \modeM\ of \cref{sec:small} an intermediate value.

\subsection{Testing with one labelling}
The mixed term has disappeared into a single squared norm, which we can test with one labelling as in \cref{lem:variational}. Let $T_{IJ}$ denote the number of \emph{ordered} pairs $(i,j)\in I\times J$ with $ij\in E$. Thus $T_{IJ}=T_{JI}$, and $T_{II}$ counts every edge inside $I$ twice. Terms belonging to an empty set are omitted.

\begin{proposition}[Master inequality]\label{prop:master}
In the situation of \cref{lem:source}, let $x,y,w$ be real numbers and put
\begin{equation}\label{eq:Fdef}
 \eta_u=kx+cw-1,\qquad\eta_v=\ell y+cw+1,\qquad
 F=S+2t(y-w)-\frac{b\eta_u^2+2e\eta_u\eta_v+a\eta_v^2}{ab-e}.
\end{equation}
Then
\begin{equation}\label{eq:master}
 \begin{aligned}
 0\le\cE:={}&F+\frac{d\sum_{i\in A}R_{vi}-(L_*-d)\,\Xi_A}{P}+t^2Z\\
 &+k\bar d_Ax^2+\ell\bar d_By^2+c\bar d_Cw^2-\sum_{I,J\in\{A,B,C\}}T_{IJ}\,\phi_I\phi_J ,
 \end{aligned}
\end{equation}
where $\phi_A=x$, $\phi_B=y$, $\phi_C=w$.
\end{proposition}

\begin{proof}
Let $\phi$ be the labelling that equals $x$, $y$, $w$ on $A$, $B$, $C$, is zero outside $\{u,v\}\cup A\cup B\cup C$, and has values $\phi_u,\phi_v$ to be chosen. In ordinary coordinates $D=\bone_B/\ell-\bone_C/c$, so \cref{lem:variational} with $Y=X_v-tD$ gives
\begin{equation}\label{eq:test}
 \norm{X_v-tD}^2\ge2(\phi_v-\phi_u)-2t(y-w)-Q(\phi).
\end{equation}
Expand $Q(\phi)=\sum_id_i\phi_i^2-\sum\phi_i\phi_j$, where the second sum is over ordered pairs of adjacent vertices. Edges between two vertices of label zero contribute nothing, whatever the order of the graph, and edges from $A\cup B\cup C$ to vertices of label zero are accounted for by the degree terms. The terms of the right side of \eqref{eq:test} that involve $\phi_u,\phi_v$ are
\[
 -a\phi_u^2-b\phi_v^2+2e\phi_u\phi_v+2\eta_u\phi_u+2\eta_v\phi_v .
\]
The maximum of this expression is attained where $a\phi_u-e\phi_v=\eta_u$ and $b\phi_v-e\phi_u=\eta_v$, and equals $(b\eta_u^2+2e\eta_u\eta_v+a\eta_v^2)/(ab-e)$. With this choice,
\[
 \norm{X_v-tD}^2\ge-2t(y-w)+\frac{b\eta_u^2+2e\eta_u\eta_v+a\eta_v^2}{ab-e}
 -k\bar d_Ax^2-\ell\bar d_By^2-c\bar d_Cw^2+\sum_{I,J}T_{IJ}\phi_I\phi_J .
\]
Combining this with \eqref{eq:source} gives \eqref{eq:master}.
\end{proof}

The rest of the paper forces $\cE<0$ by choosing the three labels $x,y,w$ so that the costs of additional edges cancel or have a known sign. For this we need upper bounds for the pair ratios $R_{vi}$ and for $Z$.

\subsection{A rational form of the switch inequality}
\begin{definition}\label{def:U}
Let $b\le j\le i\le a$ be integers, $f\in\{0,1\}$, $0\le r\le j-f$ real, and let $\widetilde M\in(0,1]$. Put
\begin{equation}\label{eq:U0}
 \begin{aligned}
 E&=\min\{2/b,\ K_i\},\qquad \ell'=j-f-r,\qquad X_0=2/b,\qquad Y_0=X_0^2,\\
 H&=\frac{(i-j)(1-E)^2}4,\\
 U_0(i,j,f,r;\widetilde M)&=
 \frac{4+\ell'Y_0^2/(4+2Y_0)+HX_0^2}
 {i+j+2f-\ell'\widetilde M/(1+Y_0/2)-(i-j)E+2X_0H},
 \end{aligned}
\end{equation}
and
\begin{equation}\label{eq:U}
 U(i,j,f,r;\widetilde M)=
 \begin{cases}
 \min\{\widetilde M,\ U_0(i,j,f,r;\widetilde M)\}&(f=0),\\
 \min\{\widetilde M,\ U_0(i,j,f,r;\widetilde M),\ E\}&(f=1).
 \end{cases}
\end{equation}
For $i<j$ these functions are defined by first exchanging $i$ and $j$. When $\widetilde M$ is omitted it is the number $M$ of \eqref{eq:Mdef}.
\end{definition}

\begin{lemma}\label{lem:rational}
Let $s,t$ be distinct vertices of degrees $i\ge j$ with adjacency $f$ and at least $r$ common neighbours. Let $\widetilde M\le1$ be an upper bound for $R_{st}$ and for all $R_{xy}$ with $x\in N(s)$, $y\in N(t)$, $x\ne y$. Then
\[
 R_{st}\le U(i,j,f,r;\widetilde M).
\]
In particular $R_{st}\le U(i,j,f,r)$ always. The denominator in \eqref{eq:U0} is at least $j$, and as a function of $r$ the bound $U_0$ is positive, decreasing and convex.
\end{lemma}

\begin{proof}
Write $R'=R_{st}$. By \cref{prop:edge} and \cref{lem:allpairs}(ii), $E$ bounds $R_{sx}$ for all $x\in N(s)$. Put $\sigma=2(\sqrt{1+R'\widetilde M}-1)$, so that $\sigma+\sigma^2/4=R'\widetilde M$. \Cref{prop:switch} gives
\[
 (i+j+2f)R'-4\le\ell'\sigma+(i-j)ER'-H(R')^2 .
\]
From $\sigma^2\ge2Y_0\sigma-Y_0^2$ we get $\sigma\le(R'\widetilde M+Y_0^2/4)/(1+Y_0/2)$, and $(R')^2\ge2X_0R'-X_0^2$. Substituting and collecting the terms in $R'$ gives $R'\le U_0$. The denominator is at least $i+j-j-(i-j)=j$ since $\ell'\le j$ and $\widetilde M,E\le1$. The numerator is a positive non-increasing affine function of $r$ and the denominator a positive non-decreasing affine function of $r$, so the quotient is decreasing and convex. The bound $R'\le\widetilde M$ is the hypothesis and, for $f=1$, $R'\le E$ as noted. The choice $\widetilde M=M$ is admissible by \cref{lem:allpairs}(i); note $M\le1$ for $b\ge3$.
\end{proof}

\subsection{The difference of means}
\begin{lemma}\label{lem:Z}
If $c>0$, then
\begin{equation}\label{eq:Z}
 Z=\EE_{BC}R_{ij}-\tfrac12\EE_{BB}R_{ij}-\tfrac12\EE_{CC}R_{ij},
\end{equation}
where $\EE_{IJ}$ denotes the mean over independent uniformly distributed $i\in I$ and $j\in J$, including the diagonal when $I=J$.
\end{lemma}

\begin{proof}
For independent uniform $i,i'\in B$ and $j,j'\in C$, expanding the squares in $\norm{X_i-X_j}^2=R_{ij}$ gives $\EE_{BC}R_{ij}=\EE\norm{X_i}^2+\EE\norm{X_j}^2-2\ip{\bar X_B}{\bar X_C}$, $\frac12\EE_{BB}R_{ii'}=\EE\norm{X_i}^2-\norm{\bar X_B}^2$ and $\frac12\EE_{CC}R_{jj'}=\EE\norm{X_j}^2-\norm{\bar X_C}^2$. Subtracting gives $\norm{\bar X_B-\bar X_C}^2$.
\end{proof}

The two subtracted terms in \eqref{eq:Z} keep track of the spread within each set; they are what makes an upper bound on $Z$ improve when $B$ and $C$ have similar neighbourhoods.

\section{Minimum degree at least ten}\label{sec:large}

In this section $b\ge10$. We write
\[
 z=\frac1b,\qquad p=\frac cb,\qquad \delta_i=d_i-b\in\{0,1,2\},
\]
and we apply \cref{prop:master} with $d=L_*$, trading the whole deficit term for $\sum_AR_{vi}$. Two tasks remain: to bound $\sum_AR_{vi}$ by a quantity that decreases with the number of edges from $A$ to $B\cup C$, and to bound $Z$ by a quantity that improves when $B$ and $C$ have similar neighbourhoods. The sign conditions on explicit rational functions of $z$ that are used below were verified by computer in exact arithmetic, as follows. An interval $[s_0,s_1]$ for one of the variables is parametrized by $(s_0+s_1X)/(1+X)$ with $X\ge0$, and denominators that have been shown to be positive are cleared. If all coefficients of the resulting polynomial are non-negative, then so is the polynomial; strict inequalities also use the positivity of a leading coefficient. Where this test is inconclusive the range is bisected.

\subsection{Keeping the actual incidences}
A crude upper bound on the first mean in \eqref{eq:Z} would lose the cancellation with the other two. To see which part can cancel, replace each vertex by the sum of the coordinate vectors of its neighbours, corrected by a multiple of its own coordinate vector so that the coordinate sum is always $q=b+1$. Relative to $u$ this means
\begin{equation}\label{eq:Ydef}
 Y_i=(qI-L)X_i,\qquad W_i=\norm{Y_i}^2,\qquad W_{ij}=\norm{Y_i-Y_j}^2 .
\end{equation}

\begin{lemma}\label{lem:W}
For distinct vertices $i,j$ with adjacency $f$,
\begin{equation}\label{eq:W}
 W_{ij}=q^2R_{ij}-2b-4+\delta_i+\delta_j+2f ,
\end{equation}
and $W_i=W_{ui}$. If $c>0$, then
\begin{equation}\label{eq:ZW}
 q^2Z\le\EE_{BC}W_{ij}+\frac{2q-\bar d_B}\ell+\frac{2q-\bar d_C}c+\frac{T_{BB}}{\ell^2}+\frac{T_{CC}}{c^2}-\frac{2T_{BC}}{\ell c}.
\end{equation}
\end{lemma}

\begin{proof}
Let $\beta=e_i-e_j$. By \eqref{eq:ipL}, $\norm{(qI-L)\beta}^2=q^2\norm\beta^2-2q\,\beta\tr\beta+\beta\tr L\beta$, and $\beta\tr\beta=2$, $\beta\tr L\beta=d_i+d_j+2f$. This gives \eqref{eq:W}; $W_i=W_{ui}$ because $X_i=e_i-e_u$. For \eqref{eq:ZW} apply the same expansion to $D=\bone_B/\ell-\bone_C/c$:
\[
 q^2Z-2qD\tr D+D\tr LD=\norm{\bar Y_B-\bar Y_C}^2\le\EE_{BC}W_{ij},
\]
by convexity of the squared norm. Here $D\tr D=1/\ell+1/c$ and $D\tr LD=\bar d_B/\ell+\bar d_C/c-T_{BB}/\ell^2-T_{CC}/c^2+2T_{BC}/(\ell c)$.
\end{proof}

Thus the passage from $R_{ij}$ to $W_{ij}$ removes a term determined by the degrees and the adjacency alone, and in \eqref{eq:ZW} only the first term still needs a pair estimate; the others are affine in the means and counts appearing in \eqref{eq:master}.

\subsection{Two estimates from the switch inequality}
\begin{lemma}\label{lem:est}
Let $b\ge10$ and let $s,t$ be distinct vertices of degrees $b+d'\ge b+h'$, with adjacency $f$ and at least $b\sigma$ common neighbours, where $\sigma\le1+(h'-f)z$.
\begin{enumerate}
\item We have
\begin{equation}\label{eq:est1}
 W_{st}\le2(1-\sigma)+C_*z,\qquad
 \begin{array}{c|cc}
 C_*& f=0& f=1\\\hline
 d'=2&7&10\\
 d'\le1&11&8
 \end{array}
\end{equation}
\item If $f=0$, $h'=0$ and $d'\in\{1,2\}$, then
\begin{equation}\label{eq:est2}
 b^2\bigl(R_{st}-2z\bigr)\le\Bigl(2+\frac{3z}2\Bigr)(1-\sigma)-1+2z-(1-3z)(d'-1).
\end{equation}
\end{enumerate}
\end{lemma}

\begin{proof}
By \cref{lem:rational}, $R_{st}\le U_0(b+d',b+h',f,b\sigma)$ whenever $\sigma\ge0$; for $b\ge10$ the number $E$ in \eqref{eq:U0} is $2/b$ if $d'=0$ and $K_{b+d'}$ otherwise. For (i) substitute this bound into \eqref{eq:W}. The left sides are then convex in $\sigma$ and the right sides are affine, so it suffices to verify \eqref{eq:est1} at $\sigma=0$ and $\sigma=1+(h'-f)z$, and \eqref{eq:est2} at $\sigma=0$ and $\sigma=1$. At these endpoints the inequalities involve only $z\in(0,\frac1{10}]$ and have been verified for all $0\le h'\le d'\le2$ and $f\in\{0,1\}$. For $\sigma<0$ the bounds follow from the case $\sigma=0$.
\end{proof}

\Cref{lem:est}(ii) already controls each $R_{vi}$ with $i\in A$. For the mean in \eqref{eq:ZW}, applying \cref{lem:est}(i) to $i\in B$, $j\in C$ counts their common neighbours in $A$; the difficulty is that $A$ itself shrinks as $C$ grows. This is where a second edit pays off.

\begin{lemma}\label{lem:change}
Let $i,j$ be distinct vertices with $j\in N(u)$, $i\notin N(u)\cup\{u\}$ and $ij\notin E$, and put $g_0=1/a$. Then
\begin{equation}\label{eq:change}
 R_{ij}-R_{uj}\le\frac{(R_{uj}-g_0)R_{ui}+g_0^2}{1-g_0},\qquad
 W_{ij}-W_j\le q^2\,\frac{(R_{uj}-g_0)R_{ui}+g_0^2}{1-g_0}+\delta_i-4 ,
\end{equation}
and $R_{uj}>g_0$. The right sides are increasing in $R_{uj}$ and non-decreasing in $R_{ui}$. (This lemma does not use $b\ge10$.)
\end{lemma}

\begin{proof}
The transfer $uj\to ij$ is admissible. In \eqref{eq:transfer} take $(s,t,x)=(u,i,j)$, so that $R=R_{ui}$ and $D_x=R_{ij}-R_{uj}=:\Delta$, and use $(R_{ui}-\Delta)^2/4\ge g_0(R_{ui}-\Delta)-g_0^2$. This gives the first inequality. By \eqref{eq:W}, $W_{ij}-W_{uj}=q^2\Delta+\delta_i-\delta_u-2=q^2\Delta+\delta_i-4$. Finally $R_{uj}>1/a$ by \cref{cor:lower}.
\end{proof}

\subsection{The mean over \texorpdfstring{$B\times C$}{B x C}}
Suppose $c>0$. Missing edges to $A$ limit the number of common neighbours in $A$ that we can guarantee. For $i\in B$ and $j\in C$ we use the following counts divided by $b$:
\begin{equation}\label{eq:stars}
 d_i^*=\frac{|A\setminus N(i)|}b,\qquad n_i^*=\frac{|N(i)\cap C|}b,\qquad
 \ell_j^*=\frac{\bigl|(A\cup(C\setminus\{j\}))\setminus N(j)\bigr|}b .
\end{equation}
Write $\bar d^*$, $\bar n^*$ for the means over $B$ and $\bar\ell^*$ for the mean over $C$. Thus
\begin{equation}\label{eq:starmeans}
 \bar d^*=\frac{k\ell-T_{AB}}{b\ell},\qquad\bar n^*=\frac{T_{BC}}{b\ell},\qquad
 \bar\ell^*=\frac{kc+c(c-1)-T_{AC}-T_{CC}}{bc}.
\end{equation}

\begin{proposition}\label{prop:BC}
Let $b\ge10$ and $c>0$. Then
\begin{equation}\label{eq:BC}
 \EE_{BC}W_{ij}\le2ep^2+(4+21e)z+(2+4e)\bar d^*+\bigl(2+4e(1-p)\bigr)\bar n^*+2\bar\ell^* .
\end{equation}
\end{proposition}

We first record two counts. For $i\in B$ and $j\in C$ the number of common neighbours of $i$ and $j$ in $A$ is at least $k-bd_i^*-b\ell_j^*$, and $k/b=1-p+(2-e)z$. Hence \cref{lem:est}(i) gives
\begin{equation}\label{eq:general}
 W_{ij}\le2\ell_j^*+2d_i^*+2p-2(2-e)z+C_*z .
\end{equation}
This contains the term $2p$, which is too large for \eqref{eq:BC} when $p$ is small. On the other hand the common neighbours of $u$ and $j\in C$ are the neighbours of $j$ in $A\cup C$, together with $v$ if $e=1$; their number is exactly $b+1-b\ell_j^*$, so the common fraction of the pair $(u,j)$ is
\begin{equation}\label{eq:sprime}
 s'=1+z-\ell_j^* .
\end{equation}
Changing from the pair $(i,j)$ to the pair $(u,j)$ recovers the missing $p$, and \cref{lem:change} compares the two ratios.

\begin{proof}[Proof of \cref{prop:BC} in case \modeN]
Here $e=0$; every $i\in B$ has $\delta_i\in\{0,1\}$ and every $j\in C$ has $\delta_j=1$. If $ij\in E$, then $C_*=8$ in \eqref{eq:general}, so
\[
 W_{ij}\le2\ell_j^*+2d_i^*+2p+4z .
\]
If $ij\notin E$, we claim $W_{ij}\le2\ell_j^*+4z$. By \cref{lem:change} and \eqref{eq:W},
\[
 W_{ij}\le q^2R_{uj}-2b+1+q^2\,\frac{(R_{uj}-g_0)R_{ui}+g_0^2}{1-g_0}+\delta_i-4 ,
\]
and we may substitute $R_{ui}\le U_0(a,d_i,0,0)$ and $R_{uj}\le U_0(a,q,1,bs')$ from \cref{lem:rational}. The result is convex in $s'$. Since $j$ has degree $q$ and is adjacent to $u$ and $v$, while $uv\notin E$, we have $0\le s'\le1-z$. The claim, which reads $W_{ij}\le2(1+z-s')+4z$, is therefore implied by its validity at $s'=0$ and $s'=1-z$ for $\delta_i\in\{0,1\}$, which is again a sign condition in $z$ and has been verified.

In both cases $W_{ij}\le2\ell_j^*+2d_i^*+4z+2p\,\bone_{ij\in E}$. Averaging over $B\times C$, the last term contributes $2p\,T_{BC}/(\ell c)=2\bar n^*$. This is \eqref{eq:BC} for $e=0$.
\end{proof}

For case \modeM\ we need two further lemmas. The first uses the choice of the extreme pair, the second is a lower bound obtained from the support of a vector.

\begin{lemma}\label{lem:partner}
In case \modeM\ with $b\ge10$, let $i\in B$ be high, $j\in C$ with $ij\notin E$, and let $s\in N(i)\cap B$. Then
\begin{equation}\label{eq:partner}
 W_{ij}-W_j\le W_{is}-W_s+8z,\qquad W_{is}\le2p+2d_i^*+2d_s^*+8z .
\end{equation}
\end{lemma}

\begin{proof}
The switch $uj,is\to ij,us$ is admissible: $us\notin E$ because $s\in B$, and $ij\notin E$ by assumption. In \eqref{eq:switch} take $(s,t,x,y)$ to be $(u,i,j,s)$ and drop the square. This gives
\[
 (R_{ij}-R_{uj})-(R_{is}-R_{us})\le R_{ui}R_{js}.
\]
By \eqref{eq:W}, $W_{ij}-W_j=q^2(R_{ij}-R_{uj})-2$ and $W_{is}-W_s=q^2(R_{is}-R_{us})+2$, so
\[
 W_{ij}-W_j\le W_{is}-W_s+q^2R_{ui}R_{js}-4 .
\]
The high vertices $u,i$ are non-adjacent and share the neighbour $v$, so $q^2R_{ui}=2b+W_i\le2b+2+5z$ by \eqref{eq:W} and \cref{lem:est}(i) with $C_*=7$. With $R_{js}\le M$ this gives $q^2R_{ui}R_{js}\le(2b+2+5z)M\le4+8z$; the last inequality is a sign condition in $z$ and has been verified. For the second assertion, the adjacent vertices $i,s\in B$ have at least $k-bd_i^*-bd_s^*$ common neighbours in $A$, and $k/b=1-p+z$; \cref{lem:est}(i) with $C_*=10$ gives $W_{is}\le2(p-z+d_i^*+d_s^*)+10z$.
\end{proof}

\begin{lemma}\label{lem:support}
In case \modeM, for every $s\in B$,
\begin{equation}\label{eq:support}
 W_s\ge2p-2n_s^*-2p^2-z .
\end{equation}
\end{lemma}

\begin{proof}
Since $us\notin E$,
\[
 Y_s=(q-d_s)e_s+\bone_{N(s)}+e_u-\bone_{N(u)}
\]
has coordinates in $\{0,1,-1\}$. The negative coordinates are those in $N(u)\setminus N(s)$, and $s$ itself if $d_s=a$. As $N(u)\cap N(s)$ consists of $v$, of $k-bd_s^*$ vertices of $A$ and of $bn_s^*$ vertices of $C$, and $a-1-k=c$, their number is
\[
 \mu=a-|N(u)\cap N(s)|+\bone_{d_s=a}=b\bigl(p+d_s^*-n_s^*\bigr)+\bone_{d_s=a}.
\]
The coordinate sum of $Y_s$ is zero, so there are also $\mu$ positive coordinates. Counting the degrees in the support and at most $\mu^2$ edges between coordinates of opposite sign, $Q(Y_s)\le2\mu a+2\mu^2$. Since $\ip{Y_s}{LY_s}=Y_s\tr Y_s=2\mu$, the Cauchy--Schwarz inequality gives $4\mu^2\le W_s\,Q(Y_s)$. Put $\rho=p-n_s^*\in[0,p]$, so $\mu\ge b\rho$. Then
\[
 W_s\ge\frac{2\mu}{a+\mu}\ge\frac{2\rho}{1+2z+\rho}\ge\frac{2\rho}{1+\rho}-\frac{4\rho z}{(1+\rho)^2}\ge2\rho-2\rho^2-z\ge2p-2n_s^*-2p^2-z ,
\]
using $4\rho/(1+\rho)^2\le1$ and $\rho/(1+\rho)\ge\rho-\rho^2$. The first bound is trivial for $\mu=0$.
\end{proof}

\begin{proof}[Proof of \cref{prop:BC} in case \modeM]
Here $e=1$. For all $i\in B$, $j\in C$, \eqref{eq:general} with $C_*\le11$ gives
\begin{equation}\label{eq:generalM}
 W_{ij}\le2\ell_j^*+2d_i^*+2p+9z ,
\end{equation}
and \cref{lem:est}(i) for the adjacent pair $(u,j)$, with $C_*=10$ and the common fraction \eqref{eq:sprime}, gives
\begin{equation}\label{eq:WjM}
 W_j\le2\ell_j^*+8z .
\end{equation}
For $s\in B$ put $V_s=\min\{2p(1-p),\ 2d_s^*+2n_s^*\}$, and for $s\in C$ put $V_s=2p(1-p)$. We claim that for all $i\in B$ and $j\in C$,
\begin{equation}\label{eq:pointwiseM}
 W_{ij}\le2\ell_j^*+2d_i^*+2p^2+25z+2p(1-p)\bone_{ij\in E}+\frac1c\sum_{s\in N(i)\cap(B\cup C)}V_s .
\end{equation}
If $ij\in E$ this is \eqref{eq:generalM}. If $ij\notin E$ and $d_i\le q$, then \cref{lem:change} with $R_{ui}\le M$ and $R_{uj}\le K$ gives $W_{ij}-W_j\le13z$, again by a sign condition that has been verified, and \eqref{eq:WjM} gives $W_{ij}\le2\ell_j^*+21z$. Finally let $ij\notin E$ with $i$ high, and let $\Theta$ be the excess of $W_{ij}$ over the first four terms on the right of \eqref{eq:pointwiseM}. By \eqref{eq:generalM}, $\Theta\le2p(1-p)$. For every $s\in N(i)\cap B$, \cref{lem:partner}, \eqref{eq:WjM} and \cref{lem:support} give
\[
 W_{ij}\le\bigl(2\ell_j^*+8z\bigr)+\bigl(2p+2d_i^*+2d_s^*+8z\bigr)-\bigl(2p-2n_s^*-2p^2-z\bigr)+8z ,
\]
that is, $\Theta\le2d_s^*+2n_s^*$. Hence $\Theta\le V_s$ for every $s\in N(i)\cap(B\cup C)$. By \cref{lem:modes}(i) there are at least $c$ such vertices $s$, and the $V_s$ are non-negative, so $\Theta\le\frac1c\sum_sV_s$. This proves \eqref{eq:pointwiseM}.

Now average \eqref{eq:pointwiseM} over $B\times C$. The edge indicator contributes $2p(1-p)\,T_{BC}/(\ell c)=2(1-p)\bar n^*$, and so do the terms of the last sum with $s\in C$. A vertex $s\in B$ occurs in the last sum once for each of its neighbours $i\in B$; it has at most $a-1-(k-bd_s^*)=b(p+d_s^*)$ neighbours outside $A\cup\{v\}$. Its total contribution, before division by $\ell$, is therefore at most
\[
 \Bigl(1+\frac{d_s^*}p\Bigr)V_s\le\bigl(2d_s^*+2n_s^*\bigr)+2(1-p)d_s^*\le4d_s^*+2n_s^* .
\]
Collecting terms gives $\EE_{BC}W_{ij}\le2p^2+25z+6\bar d^*+\bigl(2+4(1-p)\bigr)\bar n^*+2\bar\ell^*$, which is \eqref{eq:BC} for $e=1$.
\end{proof}

\subsection{Choosing labels to cancel an edge count}
\begin{proposition}\label{prop:large}
The case $b\ge10$ does not occur.
\end{proposition}

\begin{proof}
We substitute the preceding bounds into \eqref{eq:master} and obtain an upper bound for $\cE$ that is affine in the six counts $T_{IJ}$ and the three mean degrees. Each of these can then be set to an end of its range, and the labels are chosen so that the ends are favourable.

\emph{Parameters.} In \cref{lem:source} take
\[
 d=L_*,\qquad h=\frac{1-ez}a,\qquad
 L_*=\begin{cases}\dfrac1a+\dfrac{q}{b^2+c}&\text{in case \modeN,}\\[2ex] K-pz^2&\text{in case \modeM.}\end{cases}
\]
The mean of $g$ over $A\cup C$ is $(1-eR)/(a-e)$ by \eqref{eq:sumsg}, which suggests a tangent point $h$ close to $1/a$. In case \modeN\ the condition $L_*\le R$ is \eqref{eq:RlowerN}. In case \modeM, \eqref{eq:Fbound} gives
\[
 R\ge K-\frac{pz^2(1+z)}{(1+2z)(1+z+pz)}\ge K-pz^2 .
\]

\emph{The sum over $A$.} Each $i\in A$ is non-adjacent to $v$, has $\delta_i\in\{1,2\}$ by \cref{lem:modes}, and shares with $v$ exactly $e+|N(i)\cap(B\cup C)|$ neighbours. \Cref{lem:est}(ii) applies to the pair $(i,v)$, and with $\lambda=(2+\frac{3z}2)z^3$ summation gives
\begin{equation}\label{eq:sumRv}
 \begin{aligned}
 \sum_{i\in A}R_{vi}&\le kU_1-\lambda\,(T_{AB}+T_{AC})-kz^2(1-3z)(\bar d_A-q),\\
 U_1&=2z+z^2\Bigl[\Bigl(2+\frac{3z}2\Bigr)(1-ez)-1+2z\Bigr].
 \end{aligned}
\end{equation}

\emph{The labels.} Put $T=t^2/q^2$ and $V_1=tA_0\ell/(q^2Pv_0)$, so that $V_1=T/c$ if $c>0$ and $V_1=0$ if $c=0$. Let
\begin{equation}\label{eq:labelslarge}
 \begin{aligned}
 r&=1-\frac{tb}\ell,&
 x&=-\frac{\bigl(1+p^2/2-(4-p)z\bigr)\,r}{qb},\\
 y&=\frac{\bigl(p+z(3+5z-9p/2)\bigr)\,r}{qb},&
 w&=\frac{d\lambda/(2P)+V_1/b}{-x}.
 \end{aligned}
\end{equation}

\emph{The affine bound.} Insert \eqref{eq:sumRv} into \eqref{eq:master}, and for $c>0$ also \eqref{eq:ZW}, \eqref{eq:BC} and \eqref{eq:starmeans}; for $c=0$ we have $t=0$, the term $t^2Z$ vanishes and the bracket multiplied by $T$ below is absent. The term $(L_*-d)\Xi_A$ vanishes because $d=L_*$. This gives
\begin{equation}\label{eq:affine}
 \begin{aligned}
 \cE\le{}&F+\frac dP\Bigl[kU_1-\lambda(T_{AB}+T_{AC})-kz^2(1-3z)(\bar d_A-q)\Bigr]\\
 &+T\Bigl[2ep^2+(4+21e)z+(2+4e)\bar d^*+\bigl(2+4e(1-p)\bigr)\bar n^*+2\bar\ell^*\\
 &\qquad+\frac{2q-\bar d_B}\ell+\frac{2q-\bar d_C}c+\frac{T_{BB}}{\ell^2}+\frac{T_{CC}}{c^2}-\frac{2T_{BC}}{\ell c}\Bigr]\\
 &+k\bar d_Ax^2+\ell\bar d_By^2+c\bar d_Cw^2-\sum_{I,J\in\{A,B,C\}}T_{IJ}\phi_I\phi_J ,
 \end{aligned}
\end{equation}
with $\bar d^*,\bar n^*,\bar\ell^*$ expressed through \eqref{eq:starmeans}. The coefficient of $T_{AC}$ in \eqref{eq:affine} is $-2xw-d\lambda/P-2V_1/b$, which is zero by the choice of $w$. The other coefficients are listed in \cref{tab:signs} together with the signs that are used.

\begin{table}[ht]
\centering
\renewcommand{\arraystretch}{1.25}
\begin{tabular}{lll}
\toprule
quantity&coefficient&sign\\
\midrule
$T_{AA}$&$-x^2$&$\le0$\\
$T_{AB}$&$-2xy-d\lambda/P-T(2+4e)/(b\ell)$&$\ge0$\\
$T_{BB}$&$T/\ell^2-y^2$&$\le0$\\
$T_{BC}$ in case \modeN&$-2yw+2T/(b\ell)-2V_1/\ell$&$\le0$\\
$\bar d_A-q$, per vertex of $A$&$x^2-dz^2(1-3z)/P$&$\le0$\\
$\bar d_B$, per vertex of $B$&$y^2-T/\ell^2$&$\ge0$\\
\bottomrule
\end{tabular}
\caption{Coefficients in the affine bound \eqref{eq:affine} and their signs for $b\ge10$.}\label{tab:signs}
\end{table}

Consequently an upper bound is obtained by setting $T_{AA}=T_{BB}=0$, $T_{AB}=k\ell$, $\bar d_A=q$ and $\bar d_B=q+e$, the largest possible value by \cref{lem:modes}. The remaining quantities are set independently to the ends of their ranges:
\[
 \begin{array}{c|ccc}
 &\bar d_C&T_{BC}&T_{CC}\\\hline
 \text{case \modeN}&q&0&0,\ c(c-1)\\
 \text{case \modeM}&b,\ a&0,\ \ell c&0,\ c(c-1)
 \end{array}
\]
(in case \modeN, $\bar d_C=q$ by \cref{lem:modes} and $T_{BC}=0$ by \cref{tab:signs}). This gives two expressions in case \modeN\ and eight in case \modeM. Some of these combinations cannot occur together in a graph; allowing them only enlarges the range. All ten expressions are strictly negative, and the signs in \cref{tab:signs} hold. These are sign conditions on rational functions of $z=1/b\in(0,\frac1{10}]$ and $\ell/(b-e)\in(0,1]$, verified as described at the beginning of this section. Hence $\cE<0$, contradicting \cref{prop:master}.
\end{proof}

The design of the labels is as follows. The coefficient of $T_{BB}$ is $T/\ell^2-y^2$, so one wants $y\ge t/(q\ell)$. Taking $x$ negative makes it possible to cancel the coefficient of $T_{AC}$ by the choice of $w$ while keeping the coefficient of $T_{AB}$ non-negative.

\section{Minimum degrees three to nine}\label{sec:small}

There are $70$ triples $(b,e,c)$ with $3\le b\le9$ and $e\le c<b-e$: $28$ in case \modeM\ and $42$ in case \modeN. For these we take maxima over integer counts directly. We continue to use \cref{prop:master}, now with
\begin{equation}\label{eq:Lstar}
 L_*=\begin{cases}\dfrac{F(c)}{1+F(c)}&\text{in case \modeM, by \eqref{eq:Fbound},}\\[2ex]
 \dfrac1a+\dfrac{b+1}{b^2+c}&\text{in case \modeN, by \eqref{eq:RlowerN}.}\end{cases}
\end{equation}
Every maximum in this section is over a stated finite range and is evaluated by computer in exact rational arithmetic; so are the finitely many auxiliary sign conditions, which are stated where they are used.

\subsection{A quick bound on the difference of means}
\begin{lemma}\label{lem:quick}
For distinct vertices $x,y$ of degrees $i,j$, $R_{xy}\ge\dfrac1{i+1}+\dfrac1{j+1}$.
\end{lemma}

\begin{proof}
For a non-edge \cref{cor:lower} gives the stronger bound $1/i+1/j$. For an edge, the bound of \cref{cor:lower} minus the asserted one equals $(i-j)^2/\bigl((ij-1)(i+1)(j+1)\bigr)\ge0$.
\end{proof}

\begin{lemma}\label{lem:calB}
For real numbers $x,y,w$ define, for $c>0$,
\begin{equation}\label{eq:calB}
 \cB(x,y,w)=F+\max_{i,j,f}\Bigl\{\ell iy^2+cjw^2+t^2\Bigl[U(i,j,f,1)-\frac{\ell-1}{\ell(i+1)}-\frac{c-1}{c(j+1)}\Bigr]\Bigr\},
\end{equation}
where $f\in\{0,1\}$, and $b\le i,j\le a$ in case \modeM, while $i\in\{b,q\}$, $j=q$ in case \modeN. For $c=0$ put $\cB(x,y,w)=F+\ell qy^2$. Then
\begin{equation}\label{eq:calBbound}
 F+t^2Z+\ell\bar d_By^2+c\bar d_Cw^2\le\cB(x,y,w).
\end{equation}
\end{lemma}

\begin{proof}
For $c=0$ this is $\bar d_B\le q$ (\cref{lem:modes}; note $c=0$ occurs only in case \modeN). Let $c>0$ and use \eqref{eq:Z}. Every pair $i\in B$, $j\in C$ has the common neighbour $v$, so $R_{ij}\le U(d_i,d_j,f_{ij},1)$ by \cref{lem:rational}. Within $B$, \cref{lem:quick} applied off the diagonal gives $\frac12\EE_{BB}R_{ii'}\ge\frac{\ell-1}\ell\,\EE_B\frac1{d_i+1}$, and similarly within $C$; the factors $(\ell-1)/\ell$ and $(c-1)/c$ account for choosing the same vertex twice. Hence the left side of \eqref{eq:calBbound} is at most $F$ plus the mean over $(i,j)\in B\times C$ of the expression in braces evaluated at $(d_i,d_j,f_{ij})$, and a mean is at most a maximum. The degree ranges are those of \cref{lem:modes}.
\end{proof}

\subsection{All adjacent extreme pairs}
\begin{proposition}\label{prop:smallM}
Case \modeM\ does not occur for $3\le b\le9$.
\end{proposition}

\begin{proof}
Give $B$ and $C$ the same label $y=w\ge0$. Then every edge inside $B\cup C$ contributes non-positively to the last sum of \eqref{eq:master}, with its sign. For a vertex $s\in A$ the only edges that remain to be accounted for are its $r_s$ edges to $B\cup C$. With $x<0$ their cost $-2xyr_s$ grows linearly in $r_s$, while the bound on $R_{vs}$ decreases, because $v$ and $s$ then have $1+r_s$ common neighbours: $R_{vs}\le U(d_s,b,0,1+r_s)$ by \cref{lem:rational}. Take
\begin{equation}\label{eq:paramM}
 \begin{gathered}
 h=K-\frac1b,\qquad d=L_*\min\Bigl\{1,\frac{b-2}4\Bigr\},\qquad
 x=-\frac{2/3-3/(2b)}{b^2},\\
 y=w=\frac{d\,\bigl[U(q,b,0,1)-U(q,b,0,b)\bigr]}{-2Px\,(b-1)} ;
 \end{gathered}
\end{equation}
the choice of $y$ equates the costs at the two ends $r_s=0$ and $r_s=b-1$ for a vertex of degree $q$. In \eqref{eq:master} drop the non-positive terms $-(L_*-d)\Xi_A/P$ and $-x^2T_{AA}$, use \eqref{eq:calBbound}, and bound the cost at each member of $A$ by the largest possible cost. Since every vertex of $A$ has degree $q$ or $a$ and at most $b-1$ neighbours in $B\cup C$,
\begin{equation}\label{eq:testM}
 \cE\le\cB(x,y,y)+k\max_{i,r}\Bigl\{ix^2-2xyr+\frac dP\,U(i,b,0,1+r)\Bigr\},
\end{equation}
the maximum being over $i\in\{q,a\}$ and $0\le r\le b-1$. The right side of \eqref{eq:testM} is strictly negative for each of the $28$ pairs $3\le b\le9$, $1\le c\le b-2$, by direct evaluation. This contradicts \cref{prop:master}.
\end{proof}

\subsection{Case \texorpdfstring{\modeN}{N}: bounds on the deficits}
In case \modeN\ the additional common neighbour $u$ of $v$ and $s\in A$ is lost, and more information is needed. For the rest of this section we are in case \modeN\ and take
\begin{equation}\label{eq:paramN}
 d=0,\qquad h=\frac1a\quad\text{except}\quad h=\frac{53}{300}\ \text{ for }(b,c)=(3,2).
\end{equation}
The term $-L_*\Xi_A/P$ of \eqref{eq:master} is then available in full. We use it by counting pairs in $A$ that share a neighbour, exactly the multiplicity that helped in \cref{sec:example}.

\begin{lemma}\label{lem:deficits}
In case \modeN\ put
\begin{equation}\label{eq:mR}
 m(\varrho)=\frac{(1-K)\varrho-1/a^2}{2(1-1/a)},\qquad m=m(L_*),\qquad n_*=m+\frac{L_*-2m}q ,
\end{equation}
and
\begin{equation}\label{eq:HHC}
 H=K-\frac{L_*+m^2}{1+L_*},\qquad H_C=K-\frac{L_*+n_*^2}{1+L_*}.
\end{equation}
For $3\le b\le9$ and $0\le c<b$ we have $0<m\le n_*<L_*<1$. Moreover $g_i\ge m(R)\ge m$ for every vertex $i\notin\{u,v\}$, $g_j\ge n_*$ for $j\in C$, and
\begin{equation}\label{eq:deficitbounds}
 0\le\xi_i\le H\quad(i\in N(u)),\qquad \xi_j\le H_C\quad(j\in C).
\end{equation}
\end{lemma}

\begin{proof}
The numerical inequalities are checked directly for the finitely many pairs $(b,c)$. For $i\in A$, \eqref{eq:transferg}, the tangent inequality $g_i^2\ge2g_i/a-1/a^2$ and $R_{ui}\le K$ give $R(1-K)\le2(1-1/a)g_i+1/a^2$, that is, $g_i\ge m(R)$. Since $m(R)\le R/2$, \cref{lem:minprinciple} extends this bound to all $i\notin\{u,v\}$: otherwise the minimum of $g$ would be below $R/2$ and attained in $A$. A vertex $j\in C$ has degree $q$ and is adjacent to $u$ and $v$, so averaging gives $qg_j\ge R+(q-2)m(R)$. As $m(\cdot)$ and $\varrho\mapsto m(\varrho)+(\varrho-2m(\varrho))/q$ are increasing and $R\ge L_*$, this gives $g_i\ge m$ and $g_j\ge n_*$.

Since $uv\notin E$, the replacement $ui\to uv$ is admissible for $i\in N(u)$. Its relative gain is $(1-R_{ui})R-R_{ui}+g_i^2\le0$ by \eqref{eq:exchange} and \eqref{eq:Rnorm}, so
\[
 R_{ui}\ge\frac{R+g_i^2}{1+R}.
\]
The right side is increasing in $R$ and in $g_i\ge0$, because $g_i\le R<1$. Substituting the lower bounds gives \eqref{eq:deficitbounds}; $\xi_i\ge0$ is \cref{prop:edge}.
\end{proof}

\subsection{A row identity for the deficits}
For distinct $i,j\in N(u)$ put
\begin{equation}\label{eq:Jdef}
 J_{ij}=\frac2b-R_{ij},\qquad \Xi=\sum_{i\in N(u)}\xi_i ,
\end{equation}
so $J_{ij}\ge0$ by \cref{lem:allpairs}(iii). Recall $p_0=K-1/b$ and set
\begin{equation}\label{eq:alphabeta}
 \alpha=\frac{1+1/b}{1-p_0},\qquad\beta=\frac{K-H-p_0}{1-p_0},\qquad\mu=\alpha+\beta-1 .
\end{equation}
For $3\le b\le9$ and $0\le c<b$ one checks $\alpha>1$ and $0<\beta<1$.

\begin{lemma}\label{lem:rowdeficit}
In case \modeN, for every $i\in N(u)$,
\begin{equation}\label{eq:rowdeficit}
 \sum_{j\in N(u)\setminus\{i\}}J_{ij}=a\,\xi_i+\Xi ,
\end{equation}
and for all distinct non-adjacent $i,j\in N(u)$,
\begin{equation}\label{eq:tangentdeficit}
 J_{ij}\ge\alpha\,\xi_i+\beta\,\xi_j .
\end{equation}
\end{lemma}

\begin{proof}
By \eqref{eq:rowR}, $\sum_{j\in N(u)}R_{ij}=aR_{ui}+\sum_{j\in N(u)}R_{uj}-2$. Substituting $R_{uj}=K-\xi_j$ and using $2aK-2=2(a-1)/b$ gives \eqref{eq:rowdeficit}. For \eqref{eq:tangentdeficit} take the tangent in \eqref{eq:rowmax} at the equality case of the complete bipartite graph:
\[
 R_{uj}(1-R_{ui})\le2p_{ij}-p_{ij}^2\le2(1-p_0)p_{ij}+p_0^2 .
\]
Substitute $2p_{ij}=2p_0+J_{ij}-\xi_i-\xi_j$, $R_{uj}=K-\xi_j$ and $1-R_{ui}=1-K+\xi_i$. The constants cancel since $K(1-K)=2p_0-p_0^2$, and we obtain
\[
 (1-p_0)J_{ij}\ge\Bigl(1+\frac1b\Bigr)\xi_i+\bigl(R_{ui}-p_0\bigr)\xi_j ,
\]
using $K+1-p_0=1+1/b$. Finally $R_{ui}-p_0\ge K-H-p_0$ by \eqref{eq:deficitbounds}.
\end{proof}

\subsection{Using a triangle at \texorpdfstring{$u$}{u} twice}
\begin{lemma}\label{lem:triangleu}
Let $(b,c)\in\{(3,0),(3,1),(4,1),(4,2)\}$ in case \modeN, and suppose that $N(u)$ contains an edge. For a number $\widetilde M\in(0,1]$ put
\begin{equation}\label{eq:D0}
 \begin{gathered}
 D_0(\widetilde M)=\frac2b-\max_{i,j\in\{q,a\}}U(i,j,1,1;\widetilde M),\qquad\eta=a-(a-2)\alpha+\beta,\\
 T_0(\widetilde M)=\frac{D_0(\widetilde M)-(\beta+\eta)H}{1-\beta}.
 \end{gathered}
\end{equation}
Then $D_0(M)\ge(\alpha+\beta)H$, $\eta\ge0$, and the number $r_0=K-T_0(M)/a$ satisfies $0<r_0<K$. With
\begin{equation}\label{eq:Mtilde}
 \widetilde M=\max\Bigl\{\frac2b,\ \frac{r_0}{1-r_0}\Bigr\}<M
\end{equation}
we have $R_{xy}\le\widetilde M$ for all pairs $x\ne y$, and $D_0(\widetilde M)\ge(\alpha+\beta)H$. Moreover
\begin{equation}\label{eq:XiAtriangle}
 \Xi\ge T_0(\widetilde M),\qquad\Xi_A\ge T_0(\widetilde M)-cH_C .
\end{equation}
\end{lemma}

\begin{proof}
The numerical assertions are verified for the four pairs $(b,c)$. Let $\widetilde M$ be any bound valid for all pairs with $D_0(\widetilde M)\ge(\alpha+\beta)H$; initially $\widetilde M=M$. Two adjacent vertices of $N(u)$ have degrees in $\{q,a\}$ and the common neighbour $u$, so $J_{ij}\ge D_0(\widetilde M)$ for them by \cref{lem:rational}. As $D_0(\widetilde M)\ge(\alpha+\beta)H\ge\alpha\xi_i+\beta\xi_j$, the linear bound \eqref{eq:tangentdeficit} then holds for adjacent pairs in $N(u)$ as well. Let $ij_0$ be an edge inside $N(u)$ and consider the row \eqref{eq:rowdeficit} at $i$. Use $D_0$ on the pair $ij_0$ and the linear bound on the other $a-2$ pairs, whose second deficits sum to $\Xi-\xi_i-\xi_{j_0}\ge\Xi-\xi_i-H$:
\[
 a\xi_i+\Xi\ge D_0+(a-2)\alpha\xi_i+\beta(\Xi-\xi_i-H).
\]
Rearranging, $(1-\beta)\Xi\ge D_0-\beta H-\eta\xi_i\ge D_0-(\beta+\eta)H$, since $\eta\ge0$ and $\xi_i\le H$. Thus $\Xi\ge T_0(\widetilde M)$.

Applying this with $\widetilde M=M$, some edge $ui$ at $u$ has $R_{ui}\le K-T_0(M)/a=r_0$. By \eqref{eq:optimal} without the square, this one edge bounds every non-edge by $r_0/(1-r_0)$, and edges are bounded by $2/b$ (\cref{lem:allpairs}). Hence the number $\widetilde M$ of \eqref{eq:Mtilde} bounds all pairs, and the first part applies once more with this smaller bound. The last inequality follows from $\Xi=\Xi_A+\sum_{j\in C}\xi_j$ and \eqref{eq:deficitbounds}.
\end{proof}

\subsection{Two exceptional triples}
\begin{lemma}\label{lem:independent}
In case \modeN\ with $b=3$ and $c\in\{0,1\}$, both $N(u)$ and $N(v)$ are independent sets.
\end{lemma}

\begin{proof}
Take $x=0$ and $y=w\ge0$ in \eqref{eq:master}. Then every edge term in the last sum of \eqref{eq:master} is non-positive, and by \eqref{eq:calBbound}
\[
 \cE\le\cB(0,y,y)-\frac{L_*\Xi_A}P-y^2\bigl(T_{BB}+T_{CC}+2T_{BC}\bigr).
\]
If $N(u)$ contains an edge, \cref{lem:triangleu} gives the smaller bound $\widetilde M$ and $\Xi_A\ge T_0(\widetilde M)-cH_C$. If $N(v)=B\cup C$ contains an edge, the last term is at most $-2y^2$. The two tests are
\begin{equation}\label{eq:testexc}
 \begin{aligned}
 \cE&\le\cB(0,y,y)-\frac{L_*\bigl(T_0(\widetilde M)-cH_C\bigr)}P<0
   &&\text{at }y=\tfrac9{100},\text{ with }\widetilde M\text{ in place of }M,\\
 \cE&\le\cB(0,y,y)-2y^2<0
   &&\text{at }y=\tfrac17\ (c=0),\ \ y=\tfrac3{25}\ (c=1),\text{ with }M .
 \end{aligned}
\end{equation}
Both hold by direct evaluation, contradicting \cref{prop:master}.
\end{proof}

These two triples are completed in \cref{sec:last}.

\subsection{The other \texorpdfstring{$40$}{40} non-adjacent triples}
Let $(b,c)$ be one of the remaining $40$ pairs in case \modeN. Only for $(b,c)=(4,1)$ and $(4,2)$ we split into two branches according to whether $N(u)$ contains an edge:
\begin{itemize}[leftmargin=2.2em]
\item \emph{triangle branch}: $N(u)$ contains an edge; then the bound $\widetilde M$ of \cref{lem:triangleu} replaces $M$ in every occurrence of $U$ below;
\item \emph{independent branch}: $N(u)=A\cup C$ is independent; then $T_{AC}=0$ and the original $M$ is used.
\end{itemize}
For all other pairs the original $M$ is used. We write $\widehat M$ for the bound in force.

The row identity \eqref{eq:rowdeficit} involves $C$, but we need a bound on $\Xi_A$ alone.

\begin{lemma}\label{lem:XiA}
Put
\begin{equation}\label{eq:D1}
 D_1=\frac2b-\max_{d'\in\{q,a\}}U(d',q,1,1;\widehat M),\qquad\omega=D_1-H_C-\mu H .
\end{equation}
Then $J_{ij}-\xi_j\ge\mu\,\xi_i+\omega\,\bone_{ij\in E}$ for all $i\in A$, $j\in C$, and
\begin{equation}\label{eq:XiA2}
 (a+k-c\mu)\,\Xi_A\ge\sum_{\substack{i,j\in A\\ i\ne j}}J_{ij}+\omega\,T_{AC}.
\end{equation}
\end{lemma}

\begin{proof}
If $ij\notin E$, \eqref{eq:tangentdeficit} holds in both orders; putting the larger coefficient $\alpha$ on the larger of the two deficits gives $J_{ij}-\xi_j\ge(\alpha+\beta-1)\xi_i$ in either case, because $\alpha>1>\beta>0$. If $ij\in E$, then $J_{ij}\ge D_1$ by \cref{lem:rational} (the common neighbour is $u$), so $J_{ij}-\xi_j\ge D_1-H_C=\omega+\mu H\ge\omega+\mu\xi_i$. Summing \eqref{eq:rowdeficit} over $i\in A$ gives $a\Xi_A+k(\Xi_A+\Xi_C)$ on the right, where $\Xi_C=\sum_{j\in C}\xi_j$, and on the left the sum over pairs in $A$ plus $\sum_{i\in A,j\in C}J_{ij}\ge k\Xi_C+c\mu\Xi_A+\omega T_{AC}$.
\end{proof}

\begin{lemma}\label{lem:overlap}
For a pair of distinct vertices of $A$ of degrees $i,j\in\{q,a\}$, with adjacency $f$ and at least $r$ common neighbours, the ratio is at most $U_*(i,j,f,r)$, where
\begin{equation}\label{eq:Ustar}
 \begin{gathered}
 U_*(i,j,f,r)=\min\Bigl\{\frac2b,\ U(i,j,f,r;M_A)\Bigr\},\\
 M_A=\widehat M\ \text{ if }c>0,\qquad
 M_A=M':=\max_{i,j\in\{q,a\},\,f\in\{0,1\}}U(i,j,f,0)\ \text{ if }c=0 .
 \end{gathered}
\end{equation}
Let $x\ne0$ and $\sigma>0$ be real numbers and put
\begin{equation}\label{eq:rhogamma}
 \begin{gathered}
 \rho=\frac{L_*}{P\,(a+k-c\mu)},\qquad\gamma=\frac{x^2}{2\rho\,(k-1)},\\
 O=\max\Bigl\{U_*(i,j,f,r)-\frac2b+\sigma(r-1)+\gamma(i+j-2q)\Bigr\},
 \end{gathered}
\end{equation}
the maximum being over $i,j\in\{q,a\}$, $f\in\{0,1\}$ and $1\le r\le\min(i,j)-f$; here $a+k-c\mu>0$ in all cases considered. For $s\in B\cup C$ let $m_s=|N(s)\cap A|$. Then
\begin{equation}\label{eq:overlap}
 \sum_{\substack{i,j\in A\\ i\ne j}}J_{ij}\ \ge\ \sigma\sum_{s\in B\cup C}m_s(m_s-1)+2\gamma(k-1)k\,(\bar d_A-q)-k(k-1)\,O .
\end{equation}
\end{lemma}

\begin{proof}
The bound $2/b$ is \cref{lem:allpairs}(iii). For $c>0$ the bound $U(\cdot;\widehat M)$ is \cref{lem:rational}. For $c=0$, all neighbours of members of $A$ have degree $q$ or $a$ by \cref{lem:modes}(ii), and so have the members of $A$; every pair of vertices with degrees in $\{q,a\}$ has ratio at most $M'$ by \cref{lem:rational}, so $M'$ is an admissible value of $\widetilde M$ in \cref{lem:rational} for pairs in $A$. By the definition of $O$, a pair $i\ne j$ in $A$ with $r_{ij}$ common neighbours satisfies $J_{ij}\ge\sigma(r_{ij}-1)+\gamma(d_i+d_j-2q)-O$. Sum over the $k(k-1)$ ordered pairs: the common neighbours other than $u$ include every $s\in B\cup C$ adjacent to both, so $\sum(r_{ij}-1)\ge\sum_sm_s(m_s-1)$, and $\sum(d_i+d_j-2q)=2(k-1)k(\bar d_A-q)$.
\end{proof}

As in \cref{sec:example}, this is a bound that is linear in the number of additional common neighbours, with a correction for the degrees; $O$ is the least error for which it holds, and the choice of $\gamma$ makes the degree correction cancel the additional degrees of $A$ in \eqref{eq:master}.

\begin{proposition}\label{prop:smallN}
Let $3\le b\le9$ in case \modeN, with $(b,c)\notin\{(3,0),(3,1)\}$. Choose $x,y,w$ and $\sigma$ as in \cref{tab:levels}, and put
\begin{equation}\label{eq:C0}
 C_0=F+q\,(kx^2+\ell y^2+cw^2)+\rho\,k(k-1)\,O,\qquad
 J(m,g)=-2xgm-\rho\sigma\,m(m-1).
\end{equation}
\begin{enumerate}
\item If $c=0$, then
\begin{equation}\label{eq:test0}
 \cE\le C_0+\ell\max_{0\le m\le\min(k,b)}J(m,y).
\end{equation}
\item If $c>0$, define for integers $m,n\ge0$ and $f\in\{0,1\}$
\begin{equation}\label{eq:Pmnf}
 \begin{aligned}
 P_{mn1}&=\max_{d'\in\{b,q\}}U(d',q,1,1;\widehat M),\\
 P_{mn0}&=J_0+\frac{(J_0-1/a)R_0+1/a^2}{1-1/a},\\
 J_0&=U(a,q,1,n;\widehat M),\qquad R_0=\max_{d'\in\{b,q\}}U(a,d',0,m;\widehat M),
 \end{aligned}
\end{equation}
and, with $s_B=\ell$, $s_C=c$, $\phi_B=y$, $\phi_C=w$,
\begin{equation}\label{eq:C1}
 C_1=C_0-\frac{t^2}q\Bigl(2-\frac1\ell-\frac1c\Bigr)
 +\sum_{I\in\{B,C\}}s_I(s_I-1)\max\Bigl\{0,\Bigl(\frac t{qs_I}\Bigr)^2-\phi_I^2\Bigr\}.
\end{equation}
Then
\begin{equation}\label{eq:test1}
 \cE\le C_1+\max_{m,n,f}\Bigl\{\ell J(m,y)+c\bigl[J(n,w)-\rho\,\omega\,n\bigr]-2\ell c\,ywf+t^2P_{mnf}\Bigr\},
\end{equation}
the maximum being over $0\le m\le\min(k,b)$, $0\le n\le\min(k,q-2)$ and $f\in\{0,1\}$, with $n$ restricted to $0$ in the independent branch for $(b,c)=(4,1),(4,2)$.
\end{enumerate}
The right sides of \eqref{eq:test0} and \eqref{eq:test1} are strictly negative in all cases. Consequently none of these cases occurs.
\end{proposition}

\begin{table}[ht]
\centering
\renewcommand{\arraystretch}{1.15}
\begin{tabular}{lrrr}
\toprule
condition (use the first applicable row)&$-100b^2x$&$100b^2y$&$100b^2w$\\
\midrule
$b=4$, $c\in\{1,2\}$, $N(u)$ independent&$35$&$55$&$75$\\
$b=3$, $c=2$&$25$&$50$&$46$\\
$c=0$&$25$&$80$&$0$\\
$c=1$&$28$&$62$&$67$\\
$c=2$&$35$&$47$&$47$\\
$c=3$&$45$&$34$&$32$\\
$c=4$&$52$&$32$&$24$\\
$c\ge5$&$52$&$32$&$15$\\
\bottomrule
\end{tabular}
\caption{Labels for \cref{prop:smallN}. The slope is $\sigma=\frac{49}{40}\,b^{-3}$ for $(b,c)=(3,2)$; $\sigma=\frac{2b}q\,b^{-3}$ for $c=0$ and in the triangle branch for $(b,c)=(4,1),(4,2)$; and $\sigma=\bigl(2-\frac1b\bigr)b^{-3}$ otherwise.}\label{tab:levels}
\end{table}

\begin{proof}
With $d=0$, \eqref{eq:master} reads $\cE=F-L_*\Xi_A/P+t^2Z+k\bar d_Ax^2+\ell\bar d_By^2+c\bar d_Cw^2-\sum T_{IJ}\phi_I\phi_J$. By \eqref{eq:XiA2} and \eqref{eq:overlap},
\[
 -\frac{L_*\Xi_A}P\le-\rho\sigma\sum_{s\in B\cup C}m_s(m_s-1)-x^2k(\bar d_A-q)+\rho\,k(k-1)\,O-\rho\,\omega\,T_{AC},
\]
since $2\rho\gamma(k-1)=x^2$. Together with $k\bar d_Ax^2$ this leaves $kqx^2$. Further $\bar d_B\le q$ and $\bar d_C=q$ by \cref{lem:modes}, we drop $-x^2T_{AA}\le0$, and $T_{AB}=\sum_{s\in B}m_s$, $T_{AC}=\sum_{s\in C}m_s$. Hence
\begin{equation}\label{eq:pervertex}
 \cE\le C_0+\sum_{s\in B}J(m_s,y)+\sum_{s\in C}\bigl[J(m_s,w)-\rho\,\omega\,m_s\bigr]-y^2T_{BB}-w^2T_{CC}-2yw\,T_{BC}+t^2Z .
\end{equation}
A vertex with label $g$ and $m$ neighbours in $A$ thus contributes one linear term from its $m$ edges and one quadratic term from the ordered pairs they create. A vertex of $B$ has degree at most $q$ and is adjacent to $v$, so $m_s\le\min(k,b)$; a vertex of $C$ has degree $q$ and is adjacent to $u,v$, so $m_s\le\min(k,q-2)$. If $c=0$, then $t=0$, and dropping $-y^2T_{BB}$ gives \eqref{eq:test0}.

Let $c>0$. We bound $Z$ through \eqref{eq:Z}. Let $i\in B$, $j\in C$, $m=m_i$, $n=m_j$ and $f=\bone_{ij\in E}$; we claim $R_{ij}\le P_{mnf}$. If $ij\in E$ this is \cref{lem:rational}, with the common neighbour $v$. If $ij\notin E$, the first inequality of \cref{lem:change}, which is valid for all $b\ge3$, gives
\[
 R_{ij}\le R_{uj}+\frac{(R_{uj}-1/a)R_{ui}+1/a^2}{1-1/a},
\]
and the right side is increasing in both ratios. The non-adjacent vertices $u,i$ have at least $m$ common neighbours, so $R_{ui}\le R_0$; the adjacent vertices $u,j$ have at least $n$ common neighbours, so $R_{uj}\le J_0$. Distinct vertices inside $B$, or inside $C$, have degrees at most $q$ and hence ratio at least $2/q-2f'/q^2$, where $f'$ is their adjacency, by \cref{cor:lower}. Thus \eqref{eq:Z} gives
\[
 Z\le\EE_{BC}P_{mnf}-\frac1q\Bigl(2-\frac1\ell-\frac1c\Bigr)+\frac1{q^2}\Bigl(\frac{T_{BB}}{\ell^2}+\frac{T_{CC}}{c^2}\Bigr).
\]
In \eqref{eq:pervertex} the coefficient of $T_{BB}\in[0,\ell(\ell-1)]$ becomes $(t/(q\ell))^2-y^2$, and similarly for $T_{CC}$; allowing both counts their full range gives the constant $C_1$. All remaining terms can be written as one average over $(i,j)\in B\times C$: for instance $\sum_{s\in C}J(m_s,w)=c\,\EE_{BC}J(n,w)$ and $T_{BC}=\ell c\,\EE_{BC}f$. Bounding the average by its largest summand gives \eqref{eq:test1}. In the independent branch $T_{AC}=0$, so $n=0$.

The strict negativity is verified by direct evaluation for all cases: one bound for each of $38$ pairs $(b,c)$ and two branches for each of $(4,1)$, $(4,2)$.
\end{proof}

It is essential in \eqref{eq:test1} to maximize the sum rather than each term separately. Maximizing termwise would allow a vertex to have one number of neighbours in $A$ for the linear term, another for the pair count and a third for the comparison with $u$.

\begin{remark}[The closest comparison]\label{rem:closest}
At $(b,c)=(3,2)$ one has $k=3$, $\ell=1$, $L_*=31/55$, $P=367/75$ and $t=247/2202$. With the labels $(x,y,w)=(-25,50,46)/900$ and $\sigma=49/1080$, the maximum defining $O$ is attained at $(i,j,f,r)=(4,4,0,2)$ and equals $1/312120$; the small positive error allowed by this slope must be kept. \Cref{tab:closest} lists the right side of \eqref{eq:test1}, including $C_1$, for every $(m,n,f)$, scaled by $10^6$ and rounded up to integers. The largest entry is $-24$.
\end{remark}

\begin{table}[ht]
\centering
\renewcommand{\arraystretch}{1.15}
$\begin{array}{c|rrr|rrr}
 &\multicolumn{3}{c|}{f=0}&\multicolumn{3}{c}{f=1}\\
 m\backslash n&0&1&2&0&1&2\\\hline
 0&-7479&-3840&-3918&-22150&-18015&-17167\\
 1&-4843&-1172&-1188&-19064&-14929&-14081\\
 2&-3753&-56&-24&-17621&-13486&-12638\\
 3&-4236&-518&-448&-17821&-13686&-12838
\end{array}$
\caption{The complete check of \eqref{eq:test1} at $(b,c)=(3,2)$, scaled by $10^6$ and rounded up.}\label{tab:closest}
\end{table}

\subsection{Summary}
There are $28$ bounds \eqref{eq:testM} in case \modeM. In case \modeN\ the two tests \eqref{eq:testexc} at each of two pairs $(b,c)$, the two branches at each of two further pairs, and one bound at each of the other $38$ pairs give $46$ bounds. After multiplication by $10^6b^3$ every bound is below $-84282$ in case \modeM\ and below $-662$ in case \modeN.

\begin{corollary}\label{cor:remaining}
If $3\le b\le9$, then we are in case \modeN\ with $b=3$ and $c\in\{0,1\}$, and both $N(u)$ and $N(v)$ are independent sets. In particular the only edges with both ends in $A\cup B\cup C$ join $A$ to $B$.
\end{corollary}

\begin{proof}
Combine \cref{prop:smallM,prop:smallN,lem:independent}. Since $N(u)=A\cup C$ and $N(v)=B\cup C$ are independent, an edge inside $A\cup B\cup C$ must join $A$ to $B$.
\end{proof}

\section{The last two cases}\label{sec:last}

By \cref{cor:remaining} it remains to exclude case \modeN\ with
\begin{gather*}
 b=3,\qquad a=d_u=5,\qquad d_v=3,\qquad q=4,\qquad K=\tfrac7{15},\\
 c\in\{0,1\},\qquad k=|A|=5-c,\qquad\ell=|B|=3-c ,
\end{gather*}
where $N(u)=A\cup C$ and $N(v)=B\cup C$ are independent. The only edges inside $A\cup B\cup C$ join $A$ to $B$. Call a vertex \emph{exterior} if it lies outside $A\cup B\cup C\cup\{u,v\}$, and write
\begin{equation}\label{eq:rows}
 S_i=N(i)\cap B,\qquad t_i=|S_i|,\qquad o_i=d_i-1-t_i\quad(i\in A),\qquad n_s=|N(s)\cap A|\quad(s\in B).
\end{equation}
Thus $o_i$ is the number of exterior neighbours of $i\in A$. By \cref{lem:modes}(ii), $d_i\in\{4,5\}$ for $i\in A$, vertices of $B$ have degree $3$ or $4$, and the vertex of $C$, if any, has degree $4$. Hence $n_s\le3$ for $s\in B$. Moreover $t_i\le c$ if $d_i=5$: then $(i,v)$ is an extreme pair with at least $t_i$ common neighbours, and $c$ was chosen maximal.

We use the individual deficits $\xi_i=\frac7{15}-R_{ui}$ for $i\in A$. Two vertices of $A$ that share a neighbour in $B$ force a deficit, by \cref{lem:rowdeficit,lem:overlap}. A vertex of $A$ with several neighbours in $B$ must also have a large value of $g$, by averaging from $v$. The point is to put both demands on the same sum.

\subsection{Putting the two restrictions in the same units}
Let $\lambda=1/R$ and define, for every vertex $x$,
\begin{equation}\label{eq:Plabel}
 P_x=\frac8{5R}\Bigl(g_x-\frac R3+\frac1{40}\Bigr).
\end{equation}

\begin{lemma}\label{lem:Plabel}
\begin{enumerate}
\item $P_i\ge\xi_i$ for every $i\in A$.
\item $P$ is harmonic away from $u,v$, and $P_x\ge0$ for every $x\notin\{u,v\}$.
\item $P_u=\dfrac\lambda{25}-\dfrac8{15}$, $P_v=\dfrac\lambda{25}+\dfrac{16}{15}$ and $\sum_{i\in N(u)}P_i=\dfrac{9\lambda}5-\dfrac83$. Consequently $\lambda\ge\frac{40}{27}$, $P_u\ge-\frac{64}{135}$ and $P_v\ge\frac{152}{135}$.
\item If $x$ is an exterior neighbour of a vertex $i\in A\cup B\cup C$, then $P_x\ge P_i/5$.
\item We have
\begin{equation}\label{eq:sumP}
 \sum_{i\in A}P_i\le\Bigl(\frac95-\frac c{45}\Bigr)\lambda-\frac83-\frac{4c}{27}.
\end{equation}
\end{enumerate}
\end{lemma}

\begin{proof}
(i) The tangent at $\frac15$ in \eqref{eq:transferg} gives $R(1-R_{ui})\le\frac85g_i+\frac1{25}$ for $i\in A$. With $1-R_{ui}=\frac8{15}+\xi_i$ this is $\xi_i\le P_i$. (ii) $P$ is an affine function of $g$, and $g_x\ge m(R)=\frac R3-\frac1{40}$ for $x\notin\{u,v\}$ by \cref{lem:deficits}. (iii) Use $g_u=0$, $g_v=R$ and \eqref{eq:sumsg} with $d_u=5$. The sum is non-negative by (ii), which gives the bound on $\lambda$ and then the bounds on $P_u,P_v$. (iv) An exterior vertex $x$ is adjacent to neither $u$ nor $v$ and has degree at most five, so $P_x$ is the average of at most five non-negative values, one of which is $P_i$. (v) For $c=0$ this is (iii). For $c=1$ let $C=\{j\}$. The vertex $j$ has degree four and its two neighbours other than $u,v$ are exterior, so $4P_j\ge P_u+P_v+\frac25P_j$ by (iv), that is, $P_j\ge\frac5{18}(P_u+P_v)=\frac\lambda{45}+\frac4{27}$. Subtract this from the sum in (iii).
\end{proof}

\begin{lemma}\label{lem:fi}
For every $i\in A$,
\begin{equation}\label{eq:fi}
 P_i\ge f_i:=\frac{-\frac{64}{135}+\frac{152}{135}\cdot\frac14\Bigl(t_i+\sum_{s\in S_i}\frac{3-n_s}{20}\Bigr)}{d_i-\frac{t_i}4-\frac{o_i}5}.
\end{equation}
\end{lemma}

\begin{proof}
Let $s\in B$. Its neighbours are $v$, its $n_s$ neighbours in $A$ and exterior vertices, and its degree is three or four. If the degree is three, count $s$ itself as a fourth entry of its averaging equation. Then $4P_s$ is a sum of four entries: $P_v$, the $n_s$ values on $N(s)\cap A$, and $3-n_s$ entries that are exterior neighbours or $s$ itself. In particular $P_s\ge P_v/4$, and each of the last $3-n_s$ entries is at least $P_v/20$, by \cref{lem:Plabel}(iv). For $s\in S_i$, keeping the entry $P_i$ and discarding the other non-negative values on $A$,
\[
 4P_s\ge P_v+P_i+(3-n_s)\frac{P_v}{20}.
\]
Insert these bounds, and $P_i/5$ for each exterior neighbour, into the averaging equation $d_iP_i=P_u+\sum_{s\in S_i}P_s+\sum_xP_x$ at $i$. Moving the terms with $P_i$ to the left gives
\[
 \Bigl(d_i-\frac{t_i}4-\frac{o_i}5\Bigr)P_i\ge P_u+\frac{P_v}4\Bigl(t_i+\sum_{s\in S_i}\frac{3-n_s}{20}\Bigr),
\]
and the bounds of \cref{lem:Plabel}(iii) give \eqref{eq:fi}.
\end{proof}

For $t_i=2$ the lower bound improves with each unused place in the two lists. A single total for the number of edges between $A$ and $B$ would miss this information, which is why we enumerate patterns.

\begin{definition}\label{def:pattern}
A \emph{row} is a pair $(d,S)$ with $d\in\{4,5\}$, $S\subseteq B$, and $|S|\le c$ if $d=5$. A \emph{pattern} is a multiset of $k$ rows such that every $s\in B$ lies in at most three of the sets $S$, the set $B$ being kept labelled. The pattern of $G$ is the multiset of the rows $(d_i,S_i)$, $i\in A$.
\end{definition}

There are $749$ patterns for $c=0$ and $181$ for $c=1$. The restrictions defining a pattern hold independently of the order of $G$ and of the structure of its exterior, and the quantities $t_i$, $o_i$, $n_s$, $f_i$ depend only on the pattern.

\subsection{An upper bound for the sum}
\begin{lemma}\label{lem:V}
For real numbers $w,\zeta$ put $y=(1+2w)/4$, $a_i=\bigl(t_i(w+\zeta)+o_iw\bigr)/d_i$ for $i\in A$, and
\begin{equation}\label{eq:Q0}
 \begin{aligned}
 Q_0(w,\zeta)={}&\ell(1-w-\zeta)^2+c\bigl((1-y)^2+y^2+2(y-w)^2\bigr)+\sum_{s\in B}(3-n_s)\zeta^2\\
 &+\sum_{i\in A}\bigl[a_i^2+t_i(w+\zeta-a_i)^2+o_i(w-a_i)^2\bigr].
 \end{aligned}
\end{equation}
Then $\lambda\le Q_0(w,\zeta)$. For every pattern $Q_0$ is a positive definite quadratic polynomial, and with
\begin{equation}\label{eq:V}
 V=\Bigl(\frac95-\frac c{45}\Bigr)\min_{w,\zeta}Q_0(w,\zeta)-\frac83-\frac{4c}{27},\qquad F_i=\max\{0,f_i\},
\end{equation}
we have
\begin{equation}\label{eq:PV}
 \sum_{i\in A}P_i\le V,\qquad P_i\ge\max\{\xi_i,\ F_i\}\quad(i\in A).
\end{equation}
\end{lemma}

\begin{proof}
Label $u$ by $0$, $v$ by $1$, the exterior vertices by $w$, the vertices of $B$ by $w+\zeta$, the vertex of $C$ by $y$, and each $i\in A$ by the average $a_i$ of the labels of its neighbours. Evaluate $Q$ edge by edge, allowing all $3-n_s$ remaining places at $s\in B$ to be edges to the exterior: the edges at $v$ give $\ell(1-w-\zeta)^2$; the four edges at the vertex of $C$ give $(1-y)^2+y^2+2(y-w)^2$; the edges from $s\in B$ to the exterior give at most $(3-n_s)\zeta^2$; the edges at $i\in A$ give the bracket; and edges between exterior vertices give zero. By \cref{lem:variational}, $\lambda=1/R\le Q_0(w,\zeta)$. Positive definiteness is verified for each pattern together with the computation of the minimum, by solving the two linear equations for the critical point. Now \eqref{eq:PV} follows from \eqref{eq:sumP}, \cref{lem:Plabel} and \cref{lem:fi}.
\end{proof}

Already the inequality $\sum_{i\in A}F_i>V$, which contradicts \eqref{eq:PV}, excludes $568$ of the patterns for $c=0$ and $93$ for $c=1$.

\subsection{A lower bound from shared neighbours}
Keep $\alpha,\beta$ from \eqref{eq:alphabeta} and $U_*$ from \eqref{eq:Ustar}, with $\widehat M=M$; thus the cap $M'$ is used for $c=0$. Put
\begin{equation}\label{eq:Dij}
 \rho_c=5-c\,(\alpha+\beta-1),\qquad D_{ij}=\frac23-U_*\bigl(d_i,d_j,0,1+|S_i\cap S_j|\bigr)\quad(i\ne j\in A).
\end{equation}

\begin{lemma}\label{lem:rowsA}
For every $i\in A$,
\begin{equation}\label{eq:rowsA}
 \sum_{j\in A\setminus\{i\}}\max\bigl\{D_{ij},\ \alpha\xi_i+\beta\xi_j,\ \beta\xi_i+\alpha\xi_j\bigr\}\le\rho_c\,\xi_i+\sum_{j\in A}\xi_j .
\end{equation}
\end{lemma}

\begin{proof}
Two distinct vertices $i,j\in A$ are non-adjacent and share $u$ and every member of $S_i\cap S_j$, so $J_{ij}\ge D_{ij}$ by \cref{lem:overlap}, and $J_{ij}$ is at least each of the two linear expressions by \cref{lem:rowdeficit}. In the row identity \eqref{eq:rowdeficit} at $i$, with $a=5$, subtract for $j\in C$ the inequality $J_{ij}-\xi_j\ge(\alpha+\beta-1)\xi_i$ of \cref{lem:XiA}.
\end{proof}

The cost $\sum_A\xi_j$ is the same in every row, but some rows have much larger constants. We therefore add selected rows with multiplicities.

\begin{proposition}\label{prop:last}
Let a pattern with rows indexed by $A$ be given and let $\nu_i\in\{0,1,2\}$ for $i\in A$. Add $\nu_i$ copies of \eqref{eq:rowsA} for each $i$. For each term, bound the maximum from below by $D_{ij}$ if $D_{ij}>0$; otherwise by the linear expression that puts the coefficient $\alpha$ on the vertex with the larger value of $(t,\nu)$ in lexicographic order, ties being broken in favour of the row vertex $i$. Collect the constants into $\Gamma$ and the coefficients of $\xi_i$ on the right, minus those on the left, into $\kappa_i$; replace negative $\kappa_i$ by zero and let $\kappa=\max_i\kappa_i$. Then
\begin{equation}\label{eq:final}
 \Gamma+\sum_{i\in A}(\kappa-\kappa_i)\,F_i\le\kappa\,V .
\end{equation}
For every pattern, either $\sum_AF_i>V$ or there is a choice of multiplicities for which \eqref{eq:final} fails. Consequently the two remaining cases do not occur.
\end{proposition}

\begin{proof}
The summed inequality reads $\Gamma\le\sum_A\kappa_i\xi_i$, also after negative coefficients have been replaced by zero, because $\xi_i\ge0$. Since $\xi_i\le P_i$ and $F_i\le P_i$ by \eqref{eq:PV},
\[
 \Gamma+\sum_{i\in A}(\kappa-\kappa_i)F_i\le\sum_{i\in A}\kappa_iP_i+\sum_{i\in A}(\kappa-\kappa_i)P_i=\kappa\sum_{i\in A}P_i\le\kappa V .
\]
The second assertion is a finite computation, carried out by computer in exact rational arithmetic: for each pattern not excluded by $\sum_AF_i>V$ we try the choices of $(\nu_i)$ with all $\nu_i\le1$, and then those with maximum $2$. Using each row at most once excludes $172$ further patterns for $c=0$ and $86$ for $c=1$; allowing two copies excludes the remaining nine and two, respectively.
\end{proof}

\begin{example}[One of the last two patterns]\label{ex:last}
Let $c=1$, $B=\{s,t\}$, and take four rows of degree four with sets $\{s\},\{s\},\{t\},\{s,t\}$, numbered $1$ to $4$, and multiplicities $(\nu_i)=(2,2,1,0)$. Only the pairs $\{1,3\}$ and $\{2,3\}$ have $D_{ij}=0$; each occurs three times in the sum, with $\beta$ on vertex $3$. All other pairs have $D_{ij}=118/2601$ and occur nine times in total. Thus $\Gamma=118/289$ and
\[
 (\kappa_1,\kappa_2,\kappa_3,\kappa_4)=\bigl(5+2\rho_1-3\alpha,\ 5+2\rho_1-3\alpha,\ 5+\rho_1-6\beta,\ 5\bigr).
\]
Substitution gives $\kappa=28973/3328$, $F_4=139/4455$ and $V=664/11637$. In \eqref{eq:final} even the single correction at vertex $4$ gives $\Gamma+(\kappa-5)F_4-\kappa V>27/1000$, so \eqref{eq:final} fails.
\end{example}

\subsection{Proof of the main theorem}
\begin{proof}[Proof of \cref{thm:main}]
Let $G$ be a maximizer and suppose $a-b\ge2$. By \cref{prop:gap3}, $a=b+2$, and by \cref{prop:mindeg2}, $b\ge3$. Choose the extreme pair $(u,v)$ as in \cref{def:modes}; by \cref{lem:Bnonempty} its parameters satisfy $e\le c<b-e$. If $b\ge10$ this contradicts \cref{prop:large}. If $3\le b\le9$, \cref{cor:remaining} leaves only case \modeN\ with $b=3$, $c\in\{0,1\}$ and independent neighbourhoods, which is excluded by \cref{prop:last}. Hence $a-b\le1$.
\end{proof}

\subsection*{Acknowledgements}
The proof and its Lean formalization were developed with Astra~6.3 inside OpenAI's Codex. The author takes full responsibility for the content.

\end{document}